\documentclass[12pt]{article}
\usepackage{amsmath}
\usepackage{amsfonts}
\usepackage{amssymb,enumerate}
\usepackage{amsthm}
\usepackage{comment}
\usepackage{natbib}
\usepackage{setspace}
\usepackage{footnote}
\usepackage{tikz}
\usetikzlibrary{decorations.pathreplacing}
\usepackage{graphicx}
\usepackage{pstricks}
\usepackage{pst-plot}
\usepackage{pstricks-add} 
\usepackage{color,pstricks} 
\usepackage{colortbl} 
\usepackage{caption} 
\usepackage{subcaption}
\usepackage{epsf}
\usepackage{algorithm}
\usepackage{algpseudocode}
\usepackage{color}
\usepackage{booktabs}
\usepackage{multirow}
\usepackage{hyperref}
\usepackage{comment}
\usepackage{etoolbox}
\usepackage{bbm}
\newtheorem{assumption}{Assumption}
\hypersetup{
    unicode=false,          
    pdftoolbar=true,        
    pdfmenubar=true,        
    pdffitwindow=true,      
    pdftitle={or_schedule},    
    colorlinks=true,       
    linkcolor=blue,          
    citecolor=blue,        
    filecolor=magenta,      
    urlcolor=cyan           
}
\usepackage[top=1in, bottom=1in, left=1in, right=1in]{geometry}
\newtheorem{theorem}{Theorem}
\newtheorem{lemma}{Lemma}
\newtheorem{corollary}{Corollary}

\newcommand{\Halmos}{\qedhere}
\makeatletter
\def\do#1{\expandafter\newcommand\csname #1\endcsname{\mathcal{#1}}}
\docsvlist{I,K,R,T,G,J}
\makeatother
\newcommand{\orc}{Operations Research Center, Massachusetts Institute of Technology}

\title{Optimizing Operating Room Blocks: A Robust Optimization Approach}
\author{ Dimitris Bertsimas \thanks{Sloan School of Management, Massachusetts Institute of Technology} \and Carol Gao\thanks{\orc} \and 
Kimberly Villalobos Carballo \thanks{Tandon School of Engineering, New York University}}

\date{\today}

\begin{document}

\maketitle

\abstract{Operating rooms are among the most resource-intensive and revenue-generating units in acute care hospitals. However, fundamental scheduling decisions such as defining block times for each operating room and assigning those blocks to surgeons, are typically addressed in isolation and without accounting for surgery-level constraints; forgoing potential gains from connecting these interdependent decisions. We develop a three-stage robust optimization framework that optimizes block and surgery schedules while accounting for uncertainty in surgical demand, procedure duration, and postoperative length of stay. Since the joint block allocation formulation is intractable at realistic hospital scales, we decompose it to a robust point-estimation problem solved via a tractable cutting-plane algorithm, followed by a deterministic block allocation problem. The first stage finds a robust point-estimate of demand for each surgeon and surgery type. The second stage formulates an integer program that defines block times and assigns them to surgeons subject to surgery-level constraints including dual occupancy, equipment availability, and surgeon preferences, to satisfy the estimated demands. The third stage schedules individual cases online  so as to minimize peak inpatient census while satisfying the block schedule from the second stage and hedging against length-of-stay variability. In a simulation using data from an orthopedic institute of a large U.S.\ hospital, our framework reduces worst-case block over-allocation (excess block time allocated beyond actual surgery demand) by 54\%, worst-case total deviation by 41\%, unused block time by over 70\%, out-of-block surgeries by 40\%, and peak quarterly census by up to 15\%, all without altering surgeons' existing workday schedules. Allowing a small number of workday changes yields further gains, including an additional 7\% additive reduction in out-of-block surgeries.}




\maketitle

\section{Introduction}

Hospital administrators face a recurring challenge that has resisted simple solutions: how to allocate operating room time efficiently across surgeons and surgical specialties while accommodating demand variability, surgeon preferences, and downstream bed capacity. Operating rooms (ORs) are simultaneously the largest cost center and the largest revenue source in most acute care hospitals, accounting for roughly 30\% of expenditures and over 40\% of revenue \citep{guerriero2011operational,vargas2008operating}. Even small improvements in OR efficiency translate into substantial financial and clinical benefits, and modest reductions in peak inpatient census ease bed-management pressures throughout the hospital.

The mechanisms through which hospitals manage OR time operate at different horizons. Tactical decisions, made several months in advance, define block schedules (recurring weekly templates that allocate OR time to surgeons or specialties  \citep{or_strategic}). Operational decisions, made in the days and weeks leading up to surgery, schedule individual cases within these blocks \citep{or_operational}. The two decisions interact: a block schedule that does not match the surgeon's actual demand pattern leads to chronic over-allocation (block time released or wasted), under-allocation (surgeries booked outside assigned blocks, requiring last-minute coordination), or both. The result is operational friction that hospital schedulers, anesthesia coordinators, and surgeons all experience daily.

Three persistent gaps in current practice motivate this work.
First, block design and surgery scheduling are typically optimized in isolation. Most hospitals treat block schedules as inputs to surgery scheduling rather than treating it as a decision that should adapt to demand. As a consequence, block lengths reflect historical patterns or surgeon preferences rather than the realized distribution of surgery durations and demand. Optimization studies that bridge these decisions exist \citep{mip_block_1,agnetis2014decomposition}, but typically restrict block lengths to pre-specified full-day or half-day slots, limiting the flexibility available to administrators.
Second, uncertainty is treated individually. Surgical demand fluctuates seasonally \citep{seasonality1,seasonality2}, procedure durations vary considerably \citep{neyshabouri2017two, robust_block_1}, and postoperative length of stay is right-skewed with a long tail \citep{shi2023surgical,pro_thesis}. Existing robust formulations have addressed each of these sources individually, but rarely jointly within a single tactical framework. Moreover, robustness is typically applied at the case-scheduling stage after block schedules are fixed \citep{neyshabouri2017two}, rather than to the block-design problem itself.
Third, the operational implications of integrated, uncertainty-aware block design have not been documented at scale. Hospital administrators evaluating whether to invest in optimization-based scheduling tools need clear evidence on the magnitude of achievable gains, the operational disruption involved, and the trade-offs between block efficiency and surgeon preferences.

This paper addresses these three gaps through a three-stage robust optimization framework that jointly designs blocks, allocates them to surgeons subject to surgery-level operational constraints, and schedules individual cases online. We deploy the framework retrospectively at the orthopedic institute of a large U.S. hospital (10 ORs, 40 surgeons, 5 types of limited equipment, and hundreds of surgeries per week) over three consecutive quarters. The resulting evidence is the first systematic measurement, to our knowledge, of how much integrated, uncertainty-aware tactical scheduling can improve hospital operations in a realistic deployment setting. Specifically, our contributions are:
\begin{enumerate}
    \item A tractable integer optimization formulation for the deterministic tactical problem that simultaneously determines block design (start times, end times, and rooms), block allocation (which surgeon gets which block), and surgery-level operational constraints (dual occupancy, equipment availability, surgeon room-change preferences, early-start prioritization). To our knowledge, this combination of features has not been simultaneously incorporated in prior OR planning models.
    \item A three-stage robust framework that hedges against uncertainty in elective demand, surgery duration, and postoperative length of stay. Demand uncertainty is modeled through a data-driven uncertainty set. Duration uncertainty is captured by grouping cases into duration categories and predicting demand for each category, allowing multiple duration realizations per procedure type. Length-of-stay uncertainty is incorporated via a probabilistic robust formulation tailored for right-skewed distributions. 
    \item We derive a valid upper bound for the joint robust block-allocation problem that is intractable at realistic hospital scales and decompose it to a robust demand estimation problem followed by a deterministic block allocation problem. We then develop a tractable cutting-plane algorithm that solves the resulting robust demand estimation problem. 
    \item Empirical evidence at deployment scale. Across one year (three quarterly schedules) of retrospective evaluation, the framework reduces worst-case block over-allocation by 54\%, worst case total-deviation by 41\%, unused block time by over 70\%, and out-of-block surgeries by 41\%. Peak quarterly inpatient census falls by an average of 9.1\% and as much as 15\%. These gains are achieved without altering surgeons' existing workday schedules. Allowing a small number of workday changes (up to 5 per week) yields further additive reductions of 6\% in out-of-block surgeries, quantifying the value of incremental flexibility.
\end{enumerate}
Together, these contributions provide hospital administrators with both a methodological toolkit and concrete empirical evidence on what integrated, uncertainty-aware OR scheduling can achieve in practice.

The remainder of the paper is organized as follows. Section \ref{sec:literature} reviews related literature on OR block scheduling and uncertainty modeling. Section \ref{sec:method} develops the three-stage methodology in detail. Section \ref{sec:results} reports the empirical results from the orthopedic institute deployment. Section \ref{sec:implications} discusses managerial implications and Section \ref{sec:conclusion} concludes.

\section{Related Work}\label{sec:literature}
The first strand of literature focuses on the short-term operational problem of scheduling incoming surgeries, also referred to as surgical cases, taking OR block allocations as given
\citep{pham2008surgical, addis2016operating, marques2012integer,tsai2021efficient}.
Some works aim to unify block assignment and case scheduling by assuming that block allocations can be adjusted frequently in response to incoming cases, rather than being fixed over a longer planning horizon \citep{tanfani2010pre, guido2017hybrid}. However, this does not apply when surgeons prefer to have a recurring set of blocks for a longer horizon. 

The second strand of literature focuses on the tactical decision of defining the lengths of blocks and assigning them to surgical specialties without accounting for surgery-level assignments. 
Most works determine how much block time to allocate to each specialty, but do not explicitly decide the exact start and end times of these blocks. These works assume blocks are pre-defined time slots and treat this problem as an assignment problem of matching specialties to existing blocks that are usually full days or half days \citep{blake2002operating, penn2017multiple, block_allocation_review, belien2007building}. 
Some works go further by jointly optimizing hourly block lengths based on historical demand and assigning them to surgical specialties \citep{hosseini2015allocating, marques2019optimizing}.

More related to ours are works that optimize for both tactical and operational decisions, where blocks are designed first to repeat over a longer horizon and individual cases are assigned to the blocks as they become available. Some work develops a two-stage optimization model that assigns both blocks and surgeries in a week, assuming that the number and lengths of available blocks each day are fixed and number of blocks to assign to each specialty is fixed \citep{mip_block_1}. 
Similarly, other work proposes a decomposition approach where they first assign full-day OR sessions to specialties then assign surgeries to these sessions \citep{agnetis2014decomposition}. 
These papers assume that OR blocks are prefixed to be full-day blocks or half-day blocks, so the problem reduces to matching these existing blocks to different specialties and surgeons.
Our work extends from this by allowing flexible block design, where block lengths are endogenously determined based on demand rather than restricted to pre-specified full- or half-day slots.

Our work also contributes to the literature on addressing data uncertainty in OR scheduling. 
Several studies incorporate uncertainty in postoperative length of stay into surgical scheduling models \citep{shi2023surgical, pro_thesis}. These works employ stochastic or probabilistic robust optimization approaches to account for the long-tail right-skewed distribution of extended hospital stays.   
For surgery durations, \cite{rath2017integrated} propose a robust optimization model for integrated anesthesiologist and room scheduling, with an uncertainty set built from conditional quantile regression on historical data and calibrated against realized costs; \cite{tsang2025stochastic} address the same problem with stochastic programming and distributionally robust models over a mean--support ambiguity set. Both focus on daily scheduling with the block schedule given. Similar to \cite{rath2017integrated}, we construct the uncertainty set from historical data and calibrate its parameters on a validation period, but we apply this to surgical demand at the tactical block-design stage rather than to durations at the daily stage. Robust optimization is also used to address the uncertainty in surgery demand when assigning blocks to surgical specialties \citep{mannino2012pattern}. 
The work most closely related to ours is \cite{neyshabouri2017two}, which models both duration and length of stay uncertainties within a two-stage robust optimization framework. However, their approach addresses uncertainty only at the case scheduling stage. 

In this paper, we build on the literature by proposing a novel three-stage robust optimization framework that addresses tactical block design under surgery-level constraints and operational case scheduling, while accommodating uncertainty across demand, surgery duration, and postoperative length of stay. Our formulation enables data-driven block design based on predicted surgical demand rather than restricting allocations to pre-specified full- or half-day slots. This flexibility allows us to optimize block efficiency over a longer planning horizon while maintaining robustness to multiple sources of uncertainty.


\section{Methodology}\label{sec:method}
\begin{figure}[h!]
    \centering
    \includegraphics[width=\linewidth]{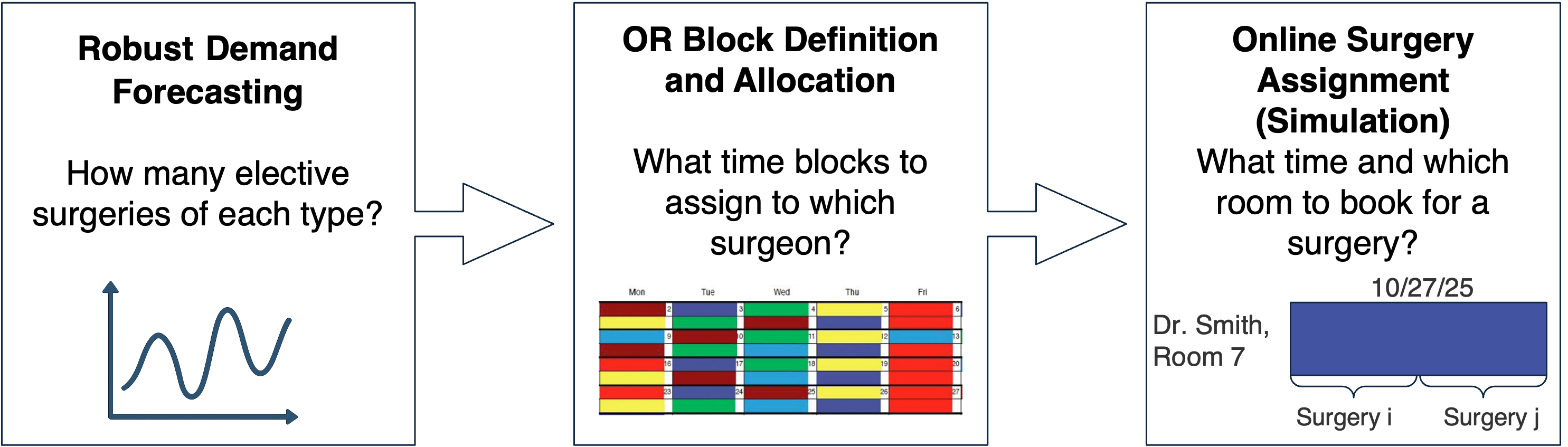}
    \caption{Optimization pipeline}
    \label{fig:pipeline}
\end{figure}

We introduce a three-stage optimization framework that predicts weekly surgery demand, designs recurring blocks assigned to surgeons, and schedules elective surgeries sequentially as they arrive. 
Section~\ref{sec:setting} describes the problem settings and assumptions. Under these assumptions, in Stage 1 (Section~\ref{sec:stage1}), we find a robust point-prediction for weekly demand by surgery type and duration, leveraging historical data. 
In Stage 2  (Section~\ref{sec:stage2}), we define weekly block schedules for each surgeon that satisfy the predicted demand from Stage 1 as well as surgery-level operational and logical constraints to minimize both the over-allocation and under-allocation of block time. 
In Stage 3 (Section~\ref{sec:stage3}), we present an online optimization approach that schedules each requested surgery using the block schedules developed in Stage 2, to minimize maximum quarterly census, accounting for previously scheduled surgeries and estimated future demand. Figure \ref{fig:pipeline} provides a visualization of the optimization pipeline.

Three sources of uncertainty arise in the pipeline: surgery demand, surgery duration, and postoperative length of stay. We address the uncertainty in surgery demand and duration in Stage 1 using a robust demand forecasting framework. Finally, since the postoperative length of stay tends to vary on the patient level, we address this source of uncertainty when assigning individual cases in Stage 3. 

\subsection{Problem Setting}\label{sec:setting}

Throughout the paper, we restrict our attention to elective surgeries, namely non-emergency surgeries scheduled weeks or months in advance. This is because elective surgeries tend to have more room for optimization, whereas emergency surgeries need to be performed as soon as possible. Typically, at each hospital, there is at least one operating room reserved for trauma or emergency surgeries. We therefore omit those surgeries. 
We solve the holistic sequential problem of both MSS (the assignment of cyclic OR blocks reserved to surgeons or specialties for elective surgeries) and SCS (the assignment of elective cases on the patient level). 

We assume that OR block schedules follow a cyclic weekly template that repeats monthly over a planning horizon (for instance every 3 or 6 months), where each weekday is associated with a predefined block allocation. Under this structure, for example, all first Mondays of a month during the planning horizon follow the same schedule, while all second Mondays of a month follow another schedule. This assumption reflects common practice in hospital operations, where block schedules are typically determined several months in advance to provide surgeons with predictable OR access and to facilitate downstream case scheduling. However, the alignment between weekdays and calendar weeks varies across months. For instance, the first Monday of a month may fall in either the first or second calendar week. This calendar-induced variation introduces additional uncertainty in patient flow and complicates the design of robust block allocations that maintain balanced census across different weekday orderings.
Table \ref{tab:notation} describes the notations for all the set and parameters used in the paper. 



\begin{table}[h!]
    \centering
    \setlength{\tabcolsep}{4pt}
    \renewcommand{\arraystretch}{1.0}
    {\small
    \begin{tabular}{l|p{0.58\textwidth}}
    Notation & Meaning \\
    \hline 
    \multicolumn{2}{c}{Sets} \\
        \hline
        $\mathcal{I}$ & Set of surgery types  \\
        $\mathcal{I}_k$ & Set of surgery types performed by surgeon $k$ \\
        $\mathcal{K}$ & Set of surgeons \\
        $\mathcal{K}_g$ & Set of surgeons in specialty $g$ \\
        $\mathcal{R}$ & Set of operating rooms \\
        $\mathcal{G}$ & Set of specialties \\
        $\mathcal{G}_j$ & Set of specialties requiring equipment $j$\\
        $\mathcal{J}$ & Set of equipment \\
        $\mathcal{H}$ & Set of time units in a day \\
        $\T_w$ & Set of workdays in week $w$ \\ 
        $M_{\text{future}}$ & 	Set of future months in the planning horizon \\
        $M_{\text{past}}$ &Set of the 12 months immediately preceding the planning horizon \\
        $\T$ & 	Set of days in the scheduling horizon\\
        $\mathcal{C}$ & Set of surgery cases to be assigned in the planning horizon\\
        \hline
        \multicolumn{2}{c}{Parameters} \\
        \hline
        $d_i$ & Duration of surgery type $i$ \\
        $d_{i,k}$ & Duration for which surgeon $k$ needs to be present for surgery type $i$ \\
        $N_{i,k,m}^w$ & Observed demand for surgery type $i$, week $w$, month $m$ \\
        $p$ & Percentile of historical 12-month deviations used to design uncertainty set \\
        $\rho_{i,k}$ & $p$th percentile of the 12-month demand deviation for surgery type $i$, surgeon $k$ \\
        $\gamma_k$ & Total demand deviation bound aggregated for surgeon $k$  \\
        $\Gamma$ & Total demand deviation bound aggregated across all surgery types\\
        $\beta$ &  	Scaling parameter for the aggregated deviation bounds\\
        $\omega$ & Weighting parameter between under- and over-allocation \\
        $n_j$ & Number of equipment $j$ available \\
        $N_k$ & Maximum number of distinct rooms surgeon $k$ can use in a day \\
        $N$ & Maximum number of blocks a room may be split into in a day \\
        $\ell_i$ & Historical average length of stay for surgery type $i$ \\
        \hline 
        \multicolumn{2}{c}{Variables} \\
        \hline
        $D^{w}_{i,k} \in \mathbb{N} $ & Estimated demand for surgery type $i$ by surgeon $k$ in week $w$ \\
        $x^{i,k}_{t,h,r} \in \{0,1\}$ & Whether surgery type $i$ by surgeon $k$ is ongoing in room $r$ at time $h$ on day $t$ \\
        $z^g_{t,h,r} \in \{0,1\}$ & Whether specialty $g$ occupies a block in room $r$ at time $h$ on day $t$ \\
        $s^g_{t,h,r} \in \{0,1\}$ & Whether specialty $g$ starts a block in room $r$ at time $h$ on day $t$ \\
        $w^k_{t,r} \in \{0,1\}$ & Whether surgeon $k$ ever uses room $r$ on day $t$ \\
        $v^{i,k}_{t,h,r} \in \{0,1\}$ & Whether surgery type $i$ is ongoing and surgeon $k$ is present in room $r$ at time $h$ on dat $t$\\
        $\Omega \in \mathbb{N}$ & Maximum daily census in the planning horizon \\
        $x^{c}_{t,h,r} \in \{0,1\}$ & Whether surgical case $c$ is ongoing in room $r$ at time $h$ on day $t$ \\
        \hline
    \end{tabular}
    }
    \caption{Notation Table}
    \label{tab:notation}
\end{table}

\subsection{Robust Demand Prediction} \label{sec:stage1}
To design block allocations, we first find a point-estimate of the weekly number of surgeries of each type that each surgeon will perform. Since block schedules recur on a monthly basis, this estimate must be robust to demand fluctuations across the months in the planning horizon. The central challenge is that any fixed point estimate will inevitably deviate from some months' realized demand, and these deviations translate directly into over- or under-allocation of block time. Rather than simply averaging historical demand, we choose the point estimate that minimizes the worst-case allocation mismatch across all future months, protecting against demand fluctuations through a data-driven uncertainty set calibrated from historical year-over-year variation. In the following, we formalize this approach and justify the choice of point estimate through upper and lower bounds on the worst-case allocation error.

\subsubsection{Nominal Demand Estimation Problem}
We first present the nominal problem where the estimated demand minimizes its total deviation from all historically observed demands. 
Each type of surgery $i \in [\I]$ is represented by its scheduled duration $d \in \mathbb{Z}^+$ and its surgeon $k \in [\K]$. Let $\I_k \subset \I$ denote the set of possible procedure lengths  (discretized to 15-minute intervals) performed by surgeon $k$.
Let ${\bf N}_m^w$ denote the realized demand in week $w$ of each month $m$ in the planning horizon denoted by $M_{\text{future}}$.\footnote{Since week 5 contains different subset of all weekdays every month, to estimate the demand for a full week 5 that contains all weekdays, the observed count $N_{i,k,m}^5$ is rescaled  by the ratio of surgeon $k$'s feasible week-5 workdays realized in month $m$ to the number of workdays typically feasible for that surgeon in week 5. The subsequent demand estimation and block allocation problems then treat week 5 as a full week spanning all weekdays. Although no single month realizes all five weekdays of week 5, each weekday occurs in week 5 in some month across the planning horizon, so the recurring weekly template must still define a schedule for every weekday of week 5. }
Since the weekly block schedules need to recur on a monthly basis, we want to find a point-estimate demand $D^w_{i,k}$ of surgery type $i$ by surgeon $k$ that captures a typical week $w$. 
Let the binary variable $x^{i,k,w}_{t,h,r}$ denote whether surgery of type $i$ by surgeon $k$ is ongoing in room $r$ on day $t$ at time $h$ of week $w$. In other words, ${\bf x}^w$ defines both a feasible block design and a surgery schedule.
To optimize block allocation, we minimize the worst-case over-allocation and under-allocation of block time in the planning horizon. Namely, we want each surgeon to use their assigned block time as much as possible without exceeding their block time. 
Let $U({\bf x}^w, {\bf d}, {\bf N}_m^w)$ denote the total under-allocation of block time given realized demand ${\bf N}_m^w$, block allocation and surgery scheduling ${\bf x}^w$ and surgery duration ${\bf d} \in \mathbb{Z}^{+|I|\times|K|}$. Formally,  under-allocation is defined as
$$
U({\bf x}^w, {\bf d}, {\bf N}_m^w) = \displaystyle \sum_{k \in \K} \sum_{i \in \I_k} ( \displaystyle d_{i}N_{i,k,m}^w  - \sum_{t,h,r} x^{i,k,w}_{t,h,r})^+,
$$
where $f(x)^+ = \max(f(x), 0)$.
Similarly, the over-allocation of block time is given by 
$$
O({\bf x}^w, {\bf d}, {\bf N}_m^w) = \displaystyle \sum_{k \in \K} \sum_{i \in \I_k} (\displaystyle \sum_{t,h,r} x^{i,k,w}_{t,h,r} - d_{i}N_{i,k,m}^w)^+.
$$

Typically, we want to design and allocate blocks so as to minimize a multi-objective loss function that includes other terms beyond over and under-allocation. Let $Q(\mathbf{x}^w, \mathbf{d}, \boldsymbol{\ell})$ denote the remaining loss function that may depend on surgery schedule ${\bf x}^w$ but does not depend on demand $\mathbf{N}^w_m$ (e.g. hospital census, room costs, etc). Then, the problem of minimizing worst-case under-allocation, and over-allocation across the future planning horizon is given by 
\begin{align}
    \min_{\mathbf{x}^w} \max_{m \in M_{future}} & U({\bf x}^w, {\bf d}, {\bf N}_m^w) + O({\bf x}^w, {\bf d}, {\bf N}_m^w) \nonumber \\
    &+ Q(\mathbf{x}^w, \mathbf{d}, \boldsymbol{\ell}) .
\end{align}
Then the robust approach that accounts for the worst case demand in uncertainty set $\mathcal{U}$ is given by 
\begin{align}
    \min_{\mathbf{x}^w} \max_{m \in M_{future}} \max_{\mathbf{N}^w_m \in \mathcal{U}} & U({\bf x}^w, {\bf d}, {\bf N}_m^w) + O({\bf x}^w, {\bf d}, {\bf N}_m^w) \nonumber \\
    &  + Q(\mathbf{x}^w, \mathbf{d}, \boldsymbol{\ell}).
\end{align}
The high-dimensional min-max integer programming problem makes the problem difficult to scale to a realistic size. We therefore approximate the problem by first finding a robust point estimate of demand and then optimizing for $\mathbf{x}$. 

To find a good point estimate of demand that captures worst-case uncertainty, we introduce Lemma 1. 
In this lemma, we show that the worst-case allocation error is bounded by the allocation error achieved under any fixed-point demand estimate ${\bf D}^w$, and an additive error term that captures the deviation of that point estimate from the realized demands.
\begin{lemma}
    For any fixed-point demand estimate ${\bf D}^w$, the worst case over-allocation and under-allocation of blocks in the planning horizon $M_{\text{future}}$ can be upper-bounded as 
    \begin{align}
    & \min_{{\bf x}^w} \max_{m \in M_{\text{future}}} \big [ U({\bf x}^w, {\bf d}, {\bf N}_m^w)  + O({\bf x}^w, {\bf d}, {\bf N}_m^w)  \big ]\nonumber\\
    & \qquad+ Q(\mathbf{x}^w, \mathbf{d}, \boldsymbol{\ell}) \nonumber\\
    & \le \min_{{\bf x}^w} \, U({\bf x}^w, {\bf d}, {\bf D}^w) + O({\bf x}^w, {\bf d}, {\bf D}^w) \nonumber\\
    & \qquad + \max_{m \in M_{\text{future}}} {\bf d}^\top | {\bf N}_m^w - {\bf D}^w| + Q(\mathbf{x}^w, \mathbf{d}, \boldsymbol{\ell}),
    \label{eq:lemma1}
    \end{align}
    and lower-bounded as 
    \begin{align}
    & \min_{{\bf x}^w} \max_{m \in M_{\text{future}}} \bigl[ U({\bf x}^w, {\bf d}, {\bf N}_m^w)+ O({\bf x}^w, {\bf d}, {\bf N}_m^w) \bigr] \nonumber\\
    & \qquad  + Q(\mathbf{x}^w, \mathbf{d}, \boldsymbol{\ell}) \nonumber\\
    & \ge \min_{{\bf x}^w} \, U({\bf x}^w, {\bf d}, {\bf D}^{w}) + O({\bf x}^w, {\bf d}, {\bf D}^{w}) \nonumber\\
    & \qquad - \min_{m \in M_{\text{future}}} {\bf d}^\top | {\bf N}_m^w - {\bf D}^w|  + Q(\mathbf{x}^w, \mathbf{d}, \boldsymbol{\ell}).
    \label{eq:lemma1_LB}
    \end{align}
    \label{lemma1}
\end{lemma}
\proof{Proof.}
\noindent We start by analyzing the inner maximization problem. 
 Observe that by property of relu, $(x)^+ - (y)^+ \le (x-y)^+ $, for every ${\bf x}^w$, for any given month $m$,
\begin{align}
& U(\mathbf{x}^w,\mathbf{d},\mathbf{N}_m^w) - U(\mathbf{x}^w,\mathbf{d},\mathbf{D}^w) \nonumber\\
&\le \sum_{\substack{k\in\K\\ i\in\I_k}} \Bigl( d_i N^w_{i,k,m}
      - \sum_{t,h,r} x^{i,k,w}_{t,h,r} \nonumber\\
&\qquad - \Bigl( d_i D^w_{i,k}
      - \sum_{t,h,r} x^{i,k,w}_{t,h,r} \Bigr) \Bigr)^+ \nonumber\\
&= \sum_{\substack{k\in\K\\ i\in\I_k}} d_i \,(N^w_{i,k,m} - D^w_{i,k})^+ \nonumber\\
&= \mathbf{d}^\top (\mathbf{N}_m^w - \mathbf{D}^w)^+. \label{bound}
\end{align}
By the same argument, $
    O({\bf x}^w, {\bf d}, {\bf N}_m^w)- O({\bf x}^w, {\bf d}, {\bf D}^{w}) 
     \le  {\bf d}^\top(  {\bf D}^w -{\bf N}_m^w  )^+. $
Since $Q(\mathbf{x}^w, \mathbf{d}, \boldsymbol{\ell})$ does not depend on $m$, then for every ${\bf x}^w$,
\begin{align}
& \max_m \, U({\bf x}^w, {\bf d}, {\bf N}_m^w) + O({\bf x}^w, {\bf d}, {\bf N}_m^w) \nonumber\\
& \qquad + Q(\mathbf{x}^w, \mathbf{d}, \boldsymbol{\ell}) \nonumber\\
&\le \max_m \, U({\bf x}^w, {\bf d}, {\bf D}^{w}) + O({\bf x}^w, {\bf d}, {\bf D}^{w}) \nonumber\\
& \qquad + {\bf d}^\top ({\bf N}_m^w - {\bf D}^w)^+  + {\bf d}^\top ({\bf D}^w - {\bf N}_m^w)^+ \nonumber\\
& \qquad + Q(\mathbf{x}^w, \mathbf{d}, \boldsymbol{\ell}).
\end{align}
Symmetrically, for a given month $m$,
\begin{align}
    &U({\bf x}^w, {\bf d}, {\bf D}^{w})- U({\bf x}^w, {\bf d}, {\bf N}_m^w) \nonumber  \le  {\bf d}^\top ( {\bf D}^w - {\bf N}_m^w)^+, \\
    &O({\bf x}^w, {\bf d}, {\bf D}^{w})  - O({\bf x}^w, {\bf d}, {\bf N}_m^w) \le {\bf d}^\top ( {\bf N}_m^w -{\bf D}^w)^+.
\end{align}
Then, taking the maximum month $m$ of both sides yields 
\begin{align*}
    &\max_{m \in M_{\text{future}} }U({\bf x}^w, {\bf d}, {\bf N}_m^w) + O({\bf x}^w, {\bf d}, {\bf N}_m^w) \\
    &\ge U({\bf x}^w, {\bf d}, {\bf D}^{w}) + O({\bf x}^w, {\bf d}, {\bf D}^{w}) \\
    &  \quad+   \max_{m \in M_{\text{future}}} [ -{\bf d}^\top ( {\bf N}_m^w - {\bf D}^w)^+ -{\bf d}^\top ( {\bf D}^w - {\bf N}_m^w)^+  ]  \\
    & = U({\bf x}^w, {\bf d}, {\bf D}^{w}) + O({\bf x}^w, {\bf d}, {\bf D}^{w}) \\
    & \quad -  \min_{m \in M_{\text{future}}} {\bf d}^\top | {\bf N}_m^w - {\bf D}^w|.
\end{align*}
Similarly, since this holds for every ${\bf x}^w$, adding  $Q(\mathbf{x}^w, \mathbf{d}, \boldsymbol{\ell})$ to both sides and taking the outer min over ${\bf x}^w$ recovers the lower bound in \eqref{eq:lemma1_LB}.
\Halmos

Since Lemma \ref{lemma1} holds for all ${\bf D}^w$, we can choose this point-prediction of demand so as to minimize the bound gap.
Ideally, one would jointly optimize over both the block schedule ${\bf x}^w$ and the demand estimate ${\bf D}^w$; however, the resulting bilevel problem is computationally intractable at realistic scales, particularly if one aims to incorporate surgery-level scheduling decisions into block design. 
Instead, we decouple the problem. 
The error gap is bounded by 
\begin{align}
    & \max_{m \in M_{\text{future}}} {\bf d}^\top | {\bf N}_m^w - {\bf D}^w| + \min_{m \in M_{\text{future}}} {\bf d}^\top | {\bf N}_m^w - {\bf D}^w| \\
    &\le 2 \max_{m \in M_{\text{future}}} {\bf d}^\top | {\bf N}_m^w - {\bf D}^w|, 
\end{align}
and we therefore choose ${\bf D}^w$ to minimize the term $ \max_{m \in M_{\text{future}}} {\bf d}^\top | {\bf N}_m^w - {\bf D}^w| $. This captures the deviation of the point estimate from realized demands. 
Then, we choose ${\bf x}^w$ in Stage 2 to minimize the under- and over-allocation with respect to the estimated demand $\mathbf{D}^w$. 
Our demand estimation problem then becomes
\begin{align}\min_{{\bf D}^{w}}\displaystyle \max_{m \in M_{\text{future}}}{\bf d}^\top | {\bf N}_m^w - {\bf D}^w|. \label{nominal_UB}\end{align}

{
Admittedly, the magnitude of this gap depends on the realization of the true demand $\mathbf N^w$. The following result shows that for any point estimate $\mathbf D^w$, the realized deviation exceeds a quantity computable from past data with a small probability.

Formally, for each month $\tilde m$, let $\mathbf Z^w_{\tilde m} = |\mathbf N^w_{\tilde m} - \mathbf N^w_{\tilde m-12}|$ denote the vector of annual demand deviations, with components $Z^w_{i,k,\tilde m}$, and let $S^w_{\tilde m} = \mathbf{d}^\top \mathbf Z^w_{\tilde m}$ be the corresponding deviation in surgery time.
\begin{theorem}\label{thm:deviation_bound}
     For past months $\tilde m \in M_{\text{past}}$ with  $|M_{\mathrm{past}}| = n$ and a future month $m \in M_{\text{future}}$, let $S^w_{(q)}$ denote the $q$-th smallest element of $\{S^w_{\tilde m}, \forall \tilde m \in M_{\text{past}}\}$. If the random variables $S^w_{\tilde m_1}, \hdots, S^w_{\tilde m_n}, S^w_{m}$ are exchangeable, for any demand estimate $\mathbf{D}$, for every $q \in \{1, \hdots, n\}$,  
    \begin{align}
    & \mathbb{P}\Bigl( \max_{m \in M_{\text{future}}} \bigl[ U(\mathbf{x}^w,\mathbf{d},\mathbf{N}^w_m) \nonumber + O(\mathbf{x}^w,\mathbf{d},\mathbf{N}^w_m) \bigr] \nonumber\\
    & \qquad \le \max_{m \in M_{\text{future}}} \mathbf{d}^\top |\mathbf{N}_{m-12}^w - \mathbf{D}^w| + S^w_{(q)} \Bigr) \nonumber\\
    & \ge 1 - |M_{\text{future}}| \, \frac{n+1-q}{n+1}.
    \end{align}
\end{theorem}
Theorem~\ref{thm:deviation_bound} bounds the realized block-to-surgery deviation using only quantities available from the historical data. The deviation in a future month $m$ exceeds the sum of the deviation of the point estimate $\mathbf D$ from last year's demand $\mathbf N_{m-12}$ and the $q$-th smallest historical deviation with probability at most $(n+1-q)/(n+1)$. A union bound extends this to the worst-case deviation in the months in the horizon. Increasing $q$ loosens the bound but raises the confidence level. For example, with $n=12$ past months, $|M_{\text{future}}|=3$ and $q=12$, the bound holds with probability at least $0.77$. The result also motivates centering the uncertainty set at $\mathbf N_{m-12}$, since the bound is smallest when $\mathbf D$ stays close to last year's  demand in every month. The proof is given in Appendix~\ref{app:deviation_bound_proof}.
We also empirically show the bound is tight (within 5–6\% of the exact objective) on a small subset of surgeries in Appendix~\ref{app:UB}.
}

\subsubsection{Robust Demand Estimation Problem}
\begin{figure}[h!]
    \centering
    \includegraphics[width=0.9\linewidth]{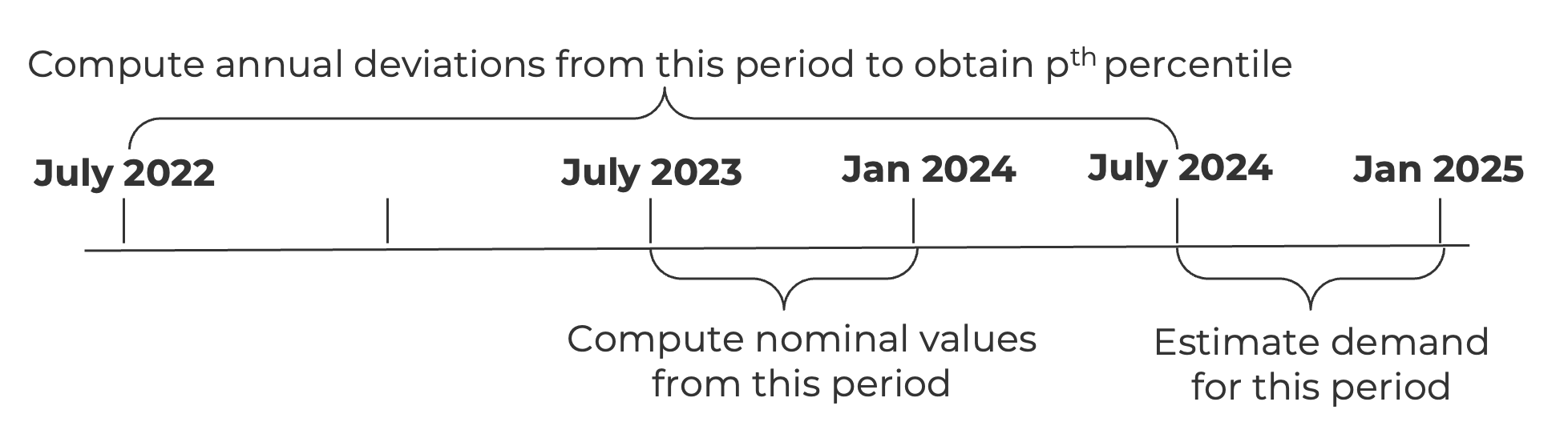}
    \caption{Robust demand prediction pipeline}
    \label{fig:stage1_pipeline}
\end{figure}
Having reduced the problem to minimizing the worst-case deviation between the point estimate and realized demand, we next characterize the range of plausible future demands. Since the true demand in a future month ${\bf N}_m^w$ is unknown, we design an uncertainty set using historical demand. Given that seasonality tends to affect surgery volumes, especially in bone and joint surgeries \citep{seasonality1, seasonality2}, we center the uncertainty set around the historical demand in the same month from one year ago, denoted by $\overline{\bf N}_{m-12}^w$. For example, if the goal is to design blocks for July 2024 -- December 2024, we use July 2023 -- December 2023 to compute nominal values. 

However, it is unlikely that July 2024 has the exact same demand as July 2023. To bound how much future demand ${\bf N}_m^w$ may deviate from nominal values $\overline{\bf N}_{m-12}^w$, we compute pairwise annual deviations over the 12 months immediately preceding the planning period. 
In the example above where the goal is to predict for July 2024 -- December 2024, we compute 12 pairwise annual deviations between July 2023 -- June 2024 and July 2022 -- June 2023. We then compute the $p$th percentile of these 12 deviations to use as the deviation bound for how much a future demand may deviate from its nominal demand obtained from the year before.  Figure \ref{fig:stage1_pipeline} provides a visualization for this robust demand forecast approach using this example. 

Let $\mathcal{U}_{ {\bf N}^w_m} $ be the uncertainty set described above that protects against these annual deviations.  
The robust version of the nominal problem in Eq. \eqref{nominal_UB} is then given by 
\begin{align} \label{robust_UB}
    \min_{{\bf D}^w }  \max_{m \in M_{\text{future}}} \max_{{\bf N}_m^w \in \mathcal{U}_{ {\bf N}^w_m}} {\bf d}^\top |{\bf N}_m^w - {\bf D}^w|.
 \end{align}
This robust formulation minimizes the worst-case over-allocation and under-allocation, under the assumption that the future demands can deviate from the nominal demands by an amount bounded by the uncertainty set. \\

\noindent \textit{Uncertainty Set Definition.} Following \citep{na2024optimization}, we construct the uncertainty set $\mathcal{U}_{ {\bf N}^w_m} $ based on three levels of variation: 
\begin{enumerate}
    \item the demand for each surgery type $i$ to be performed by each surgeon $k$, 
    \item the total number of  surgeries to be performed by surgeon $k$, 
    \item the total number of surgeries to be performed in a week. 
\end{enumerate}
Specifically, using the 12 months immediately before the planning horizon, denoted by $M_{\text{past}}$, we compute their absolute deviations from the same month 1 year before. Let $\rho_{i,k}$ represent the $p$th percentile of the difference in demand between month $m$ and the same month in the previous year $m-12$. Namely, for each surgery of type $i$ by surgeon $k$, 
\begin{align}
\rho_{i,k}^{(M_{\text{past}})} = & \operatorname{pct}_p \Bigl\{ 
\bigl| \overline N_{i,k,m}^w - \overline N_{i,k,m-12}^w \bigr| : m \in M_{\text{past}} \Bigr\}, \nonumber \\
&  \forall k \in \K,\ i \in \I_k.
\end{align}
By calibrating $p$, $\mid \overline N^w_{i,k,m-12} - N^w_{i,k,m} \mid \le \rho_{i,k}^{(M_{\text{past}})}$ ensures that the deviation in demand between a month of interest and the same month last year does not exceed the $p$th percentile of historical year-over-year deviations observed in the preceding 12 months.

Following large deviation bounds \citep{bertsimas2021probabilistic}, when surgery demands are aggregated to surgeon $k$'s level, the deviation bound should be scaled by $\sqrt{|\mathcal{I}_k|}$. Similarly, when demands are aggregated across all surgery types, the deviation bound should be scaled by $\sqrt{|\sum_{k \in \mathcal{K} }\mathcal{I}_k|}$. Therefore, we define the following deviation bounds on the aggregated demands,  
\begin{align}
    \gamma_k &= \beta \frac{1}{\sqrt{|\I_k|}}  \sum_{i \in \I_k} \rho_{i,k}^{(M_{\text{past}})}, \quad \forall k \in K, \\
    \Gamma &= \beta \frac{1}{\sqrt{|\sum_{k \in K} \I_k|}} \sum_{k \in K}  \sum_{i \in \I_k} \rho_{i,k}^{(M_{\text{past}})}, 
\end{align}
where $\beta$ is a parameter to be calibrated. 
The uncertainty set for month $m \in M_{future}$ is then given by 
\begin{align}
&\mathcal{U}_{\mathbf{N}^w_m} = \nonumber  \\
&\left \{ {\bf N}^w_m: \begin{array}{ll}
    & \mid \overline N^w_{i,k,m-12} - N^w_{i,k,m} \mid \le \rho_{i,k}^{(M_{\text{past}})} \\
    &  \forall k \in \K, i \in \I_k \\
    & \mid \displaystyle \sum_i \overline N^w_{i,k,m-12} -\sum_i N^w_{i,k,m} \mid \le \gamma_{k}^{(M_{\text{past}})} \\
    & \forall k \in \K \\
    & \mid \displaystyle  \sum_{i,k} \overline N^w_{i,k,m-12} - \sum_{i,k} N^w_{i,k,m} \mid \le \Gamma^{(M_{\text{past}})}
\end{array}
\right \}.
\end{align}

{
In Appendix~\ref{app:gurantee}, we give finite-sample probabilistic guarantees for the coverage of the uncertainty set
$\mathcal{U}_{\mathbf{N}^w_m}$. If the annual demand deviations
$|N_{i,k,m'} - N_{i,k,m'-12}|$ are exchangeable across months for each surgery type $i,k$,
then when the per-type bound $\rho_{i,k}$is the $q$-th smallest value of the $M_{\text{past}}$ historical deviations,  a future month's deviation falls within $\rho_{i,k}$ with probability at least $\frac{q}{|M_{\text{past}}|+1}$.
In addition, if deviations are independent and symmetric across surgery types, the aggregate bounds $\gamma_k$
and $\Gamma$ are exceeded with probability at most $2\exp(-\gamma_k^2/(2\sum_{i}\rho_{i,k}^2))$ and
$2\exp(-\Gamma^2/(2\sum_{k,i}\rho_{i,k}^2))$. 
In our experiments, $\gamma_k$ and $\Gamma$ are the $\beta$-scaled aggregates with $(p,\beta,\omega)$ calibrated on a validation set rather than chosen to meet a target confidence level that might be too conservative in practice. Admittedly, annual demand deviations may exhibit dependence in practice; nonetheless, our computational results show that this data-driven choice of uncertainty set performs well empirically for protecting against deviations in future months.
}

\noindent \textit{Solving the Robust Problem.} After the construction of the uncertainty set, we are then ready to solve the robust problem in Eq. \eqref{robust_UB} for a particular week $w$, which can be equivalently written as 
\begin{align} \label{master_problem}
\min_{{\bf D}^w, {\bf y}^w} \max_{{\bf N}_m^w \in \mathcal{U}_{{\bf N}^w}} \quad & \Delta^w \\
\text{s.t.} \quad & \Delta^w \ge \sum_{k \in \K}\sum_{i \in \I_k} d_{i} y_{i,k,m}^w, \nonumber\\
& \qquad \forall m \in M_{\text{future}}, \nonumber\\
& y_{i,k,m}^w \ge N^w_{i,k,m} - D^w_{i,k}, \nonumber\\
& \qquad \forall k \in \K,\ i \in \I_k,\ m \in M_{\text{future}}, \\
& y_{i,k,m}^w \ge D^w_{i,k} - N^w_{i,k,m}, \nonumber\\
& \qquad \forall k \in \K,\ i \in \I_k,\ m \in M_{\text{future}}. \label{over-allocation}
\end{align}
Since it may not always be desirable to penalize over-allocation and under-allocation equally, we can add a tuning parameter $\omega$ to \eqref{over-allocation}. The following constraint
\begin{align}
     & y_{i,k,m}^w  \ge  \omega(D^w_{i,k} - N^w_{i,k,m}) \nonumber \\
     &\quad \forall k \in \K, i \in \I_k , m \in M_{\text{future}}
\end{align}
therefore allows different penalties on over-allocation and under-allocation. 
When $\omega \neq 1$, the upper bound in \eqref{eq:lemma1} is given by 
\begin{align}
& \min_{{\bf x}^w} \max_{m \in M_{\text{future}}} \bigl[ U({\bf x}^w, {\bf d}, {\bf N}_m^w)+ \omega O({\bf x}^w, {\bf d}, {\bf N}_m^w) \bigr] \nonumber\\
& \qquad  + Q(\mathbf{x}^w, \mathbf{d}, \boldsymbol{\ell}) \nonumber\\
& \le \min_{{\bf x}^w} \, U({\bf x}^w, {\bf d}, {\bf D}^w) + \omega O({\bf x}^w, {\bf d}, {\bf D}^w) \nonumber\\
& \quad + \max_{m \in M_{\text{future}}} \bigl[ {\bf d}^\top ({\bf N}_m^w - {\bf D}^w)^+ + \omega \, {\bf d}^\top ({\bf D}^w - {\bf N}_m^w)^+ \bigr] \nonumber\\
& \qquad + Q(\mathbf{x}^w, \mathbf{d}, \boldsymbol{\ell}).
\end{align}
Note that $\omega = 1$ recovers the absolute value given in Lemma \ref{lemma1}, as 
$$
\max_{m \in M_{\text{future}}}{\bf d}^\top ( {\bf N}_m^w - {\bf D}^w)_+ + {\bf d}^\top ({\bf D}^w - {\bf N}_m^w)_+ =\max_{m \in M_{\text{future}}}{\bf d}^\top | {\bf N}_m^w - {\bf D}^w|. 
$$

Since the demand for surgeries in the uncertainty set $\mathcal{U}_{\mathbf{N}^w}$ is integer-valued, we solve problem~\eqref{master_problem} using a cutting-plane algorithm, summarized in Algorithm~\ref{alg:cutting_plane}. The algorithm iterates between a master problem and a subproblem. The master problem optimizes the point estimate $\mathbf{D}^w$ over a relaxed set of demand scenarios, initialized with the nominal demand from the same month one year prior, $\overline{\bf N}_{m-12}^w$. At each iteration, the subproblem identifies the demand realization within $\mathcal{U}_{\mathbf{N}^w}$ that maximizes the allocation mismatch given the current estimate $\mathbf{D}^{w*}$. The worst-case scenario is then added as a cut to the master problem, which is re-solved to obtain an updated estimate. This process repeats until the gap between the master and subproblem objectives falls below a prescribed tolerance, ensuring that the final point estimate is robust to all plausible demand realizations in the uncertainty set.

\begin{algorithm}[H] 
\caption{Cutting Plane Algorithm}
\label{alg:cutting_plane}
\begin{algorithmic}[1]
\State Initialize $\tau \gets 0$ and $\forall m \in M_{\text{future}}$ set
\begin{align*}
&\mathcal{U}_{{\bf N}^w_m}^0 = \{\mathbf{N}^w_m: N^w_{i,k,m,0} = \overline N^w_{i,k,m-12} \; \forall k \in \mathcal K, i \in \mathcal I_k\} 
\end{align*}
\State Solve the master problem \eqref{master_problem} with $\mathcal{U}_{\mathbf N_m^w}$ replaced by $\mathcal{U}_{\mathbf N_m^w}^0$ to obtain $\mathbf D^{w*}_0$ and $\Delta^{w*}_0$.
\For{all $m \in M_{\text{future}}$}
    \State $$SP^w_{m,0} = \max_{\mathbf{N}^w_m \in \mathcal{U}_{\mathbf{N}^w_m}} \sum_{k}\sum_{i \in I_k} d_i\big | N^w_{i,k,m} - D^{w*}_{i,k,0}\big|.$$
\EndFor

\While{$\max_{m \in M_{\text{future}}} SP^w_{m,\tau} - \Delta^{w*}_\tau > \epsilon$}
    \State Let $m^*_\tau = \arg\max_{m \in M_{\text{future}}} SP^w_{m,\tau}$ and $\mathbf{N}^{w,*}_{m^*_\tau}$ its optimal solution.
    \State Update $\mathcal{U}^{\tau+1}_{\mathbf{N}^w_m} \gets \mathcal{U}^{\tau}_{\mathbf{N}^w_m} \cup \{\mathbf{N}^{w,*}_{m^*_\tau}\}$ for $m = m^*_\tau$; \quad $\mathcal{U}^{\tau+1}_{\mathbf{N}^w_m} \gets \mathcal{U}^{\tau}_{\mathbf{N}^w_m}$ for $m \neq m^*_\tau$.
    \State Re-solve the master problem (16) with $\mathcal{U}_{\mathbf{N}^w_m}$ replaced by $\mathcal{U}^{\tau+1}_{\mathbf{N}^w_m}$ to obtain $\mathbf{D}^{w*}_{\tau+1}$ and $\Delta^{w*}_{\tau+1}$.
    \For{all $m \in M_{\text{future}}$}
        \State Solve the subproblem
        $$SP^w_{m,\tau+1} = \max_{\mathbf{N}^w_m \in \mathcal{U}_{\mathbf{N}^w_m}} \sum_{k \in \mathcal{K}} \sum_{i \in \mathcal{I}_k} d_i \big |N^w_{i,k,m} - D^{w*}_{i,k,\tau+1}\big|.$$
    \EndFor
    \State $\tau \gets \tau + 1$
\EndWhile
\State \Return $\mathbf{D}^{w*}_\tau$.

\end{algorithmic}
\end{algorithm}

\subsection{Surgeon Block Allocation}\label{sec:stage2}
After predicting the demands of surgeries for a typical week, we want to design recurring blocks that satisfy these demands. In the second stage, the goal is to define the start times, end times, and rooms of blocks for each week that will recur for the future sets of months. The scope of this stage is also optimization over a week. We solve the same algorithm for each of the five weeks of a month. 

Since surgeries are typically scheduled in 15-minute increments, we discretize a day into 15-minute units. Formally, each $h \in \mathcal{H} = \{1,2,\hdots, \overline{h}\}$ denotes a 15-min interval. For example, $h=1$ corresponds to the interval 7:00--7:15am. Blocks may be assigned to either a single surgeon or a surgical specialty (e.g. podiatry). We therefore consider the general formulation where blocks are assigned to specialties that may include one or more surgeons. Let $\K_g$ denote the set of surgeons belonging to specialty $g \in \G.$
The key decision variable is whether specialty $g \in \G$ holds a block in room $r \in \R $ at time $h$ on day $t$. Since the exact surgeries are not yet known at the time of block allocation, we use the demand of surgeries estimated in Stage 1 as placeholders for the surgeries each surgeon needs to fulfill. 

The problem can then be formulated by introducing the following binary variables:
\begin{tabular}{ll}
    $x_{t,h,r}^{i,k} \in \{0,1\}$: &\text{whether surgery of type $i$ by surgeon $k$ is ongoing} \\
     & \text{in room $r$ on day $t$ at time $h$,} \\
    $z_{t,h,r}^{g} \in \{0,1\}$: &\text{ whether specialty $g$ occupies a block at time $h$ in room $r$ on day $t$}, \\
    $s_{t,h,r}^g \in \{0,1\}$: &\text{ whether specialty $g$ starts a block at time $h$ in room $r$ on day $t$}, \\
    $w_{t,r}^k \in \{0,1\}$: &\text{whether surgeon $k$ ever uses room $r$ on day $t$}.
\end{tabular}

\noindent We consider three key objectives when designing blocks (although our framework can be adapted to include others). The first two objectives are to minimize over and under allocation.  The following constraint ensures the demand estimated from Stage 1 is satisfied. Note that $D^w_{i,k}$, which was a decision variable in stage 1, is now a data input. 
\begin{align}
    \sum_{t \in \T_w} \sum_{r \in \R} \sum_{h \in \mathcal{H}} x_{t,h,r}^{i,k} = D^w_{i,k} d_i, & \quad \forall k \in \K, i \in \I_k. \label{s2:const_demand}
\end{align}
This constraint effectively enforces over-allocation and under-allocation to both be 0 when demand exactly matches the estimated demand. This enables the isolation of the robust demand prediction problem in \eqref{robust_UB}. 
The third objective is to achieve a more balanced weekly census by minimizing the maximum weekly census, which has been a long-standing goal in hospital management. 
In addition to these operational objectives, another key objective is to maximize surgeon preferences, which consist of two components:
\begin{enumerate}
    \item surgeons prefer to start their blocks as early as possible;
    \item surgeons prefer not to change rooms in the middle of a day. 
\end{enumerate}
We therefore also minimize the number of rooms used by different surgeons and the overall starting times of blocks in the objective given by
\begin{align}
    \min_{\mathbf{x,z,s,w}, \Omega_w}  \quad & \underbrace{\lambda_1 \Omega_w}_{\text{max census}}  + \underbrace{ \lambda_2 \sum_{k \in \K} \sum_{r \in \R}  \sum_{t \in \T_w}w^k_{t,r}}_{\text{number of rooms used}} \nonumber \\
    &+ \underbrace{ \lambda_3 \sum_{g \in \G}  \sum_{r \in \R}  \sum_{t \in \T_w} \sum_{h \in \mathcal{H}} h z^g_{t,h,r}}_{\text{starting times}} \\
    \text{s.t.} \quad & \Omega_w \ge \sum_{k \in K} \sum_{i \in \I_k} \sum_{t'\in \T_{i}^{t_0}(t)} \sum_{r \in \R} \sum_{h \in \mathcal{H}} \frac{x^{i,k}_{t',h,r}}{d_i}, \nonumber \\
    & \quad \forall t \in \T_w, \forall t_0, \label{s2:census}
\end{align}
where $d_i$ is the duration of surgery type $i$. Let $t_0$ denote all the possible first days of the week that will show up in the future months, and $\T^{t_0}_i(t) \subset \T_w$ is the set of days less than $\ell_i$ days before the day of interest $t$ where $\ell_i$ is the average length-of-stay of surgery type $i$ obtained from historical data. This is a robust formulation that accounts for uncertainty in  weekday ordering because $\Omega_w$ captures the worst case of maximum census of a week across all possible orderings of weekdays in the future months. Since there are only 5 possible orderings of the 5 days in a given week, the robust formulation remains tractable after adding a constraint for each one of the possible scenarios. 

A set of logistical constraints ensure that at any given time, each room is occupied by no more than one specialty,  each surgeon is performing at most one surgery, and at most one surgeon can have an ongoing surgery in a room only if their block occupies that room at that time. Moreover,  since the decision variables are discrete, it is possible a surgery of duration $d_i$ is split up across multiple units within a day.  To avoid this, an additional set of constraints are included to ensure that if a surgery starts at time $h$, then every time point until $h+d_i$ must also be occupied by the same surgery.
Appendix \ref{app:feasibility_constraints} describes the modeling of these logistical constraints.

We then introduce the following preference constraints that are commonly assumed but may vary across hospitals: 
\begin{align}
& z_{t,h,r}^g - z_{t,h-1,r}^g \le s_{t,h,r}^g, \nonumber\\
& \qquad \forall g \in \G,\ r \in \R,\ t \in \T_w,\ h \in \mathcal{H}, \nonumber\\
& \sum_h \sum_g s_{t,h,r}^g \le N, \quad \forall r \in \R,\ t \in \T_w, \label{s2:const_room_blocks}\\
& \sum_{i \in \I_k} \sum_h x_{t,h,r}^{i,k} \le M w_{t,r}^k, \nonumber\\
& \qquad \forall k \in \K,\ r \in \R,\ t \in \T_w, \label{s2:const_relate_xw}\\
& \sum_r w_{t,r}^k = 0, \nonumber\\
& \qquad \forall k \in \K,\ t \notin \text{Workday}(k), \label{s2:const_nonworkday}\\
& \sum_r w_{t,r}^k \le N_k, \nonumber\\
& \qquad \forall k \in \K,\ t \in \text{Workday}(k). \label{s2:const_workday}
\end{align}
Specifically, Constraint \eqref{s2:const_room_blocks} states that a room cannot be split into more than $N$ different blocks on a given day by counting the number of starting points of blocks. Constraints \eqref{s2:const_relate_xw} and \eqref{s2:const_nonworkday} ensure that a surgeon can only perform surgeries on their workdays and cannot have any blocks if it is not their workday. This set of constraints is appropriate for surgeons who already have an existing schedule of surgery days and office days, in which case their blocks can only be allocated on their surgery days. Constraint \eqref{s2:const_workday} further states that on their surgery days, each surgeon can only use up to $N_k$ number of unique rooms. This number is usually set to 2, since surgeons generally prefer not to switch rooms. 
Additionally, in the case where there is a limited number of movable equipment available, the block assignment also needs to satisfy the equipment constraint that at any given time, the number of surgeons who have an ongoing block and need a certain equipment does not exceed the number of such equipment available. Let $\J$ denote the set of equipment and for each equipment $j \in \J$, let $\G_j \subset \G$ denote the set of specialties that require equipment $j$ and $n_j$ denote the number of equipment $j$ available. Then, the equipment constraint can be modeled as 
\begin{align}
        \sum_{r \in \R} \sum_{g \in \G_j} z^g_{t,h,r} \le n_j \quad \forall j \in J, t \in \T_w, h \in \mathcal{H}. \label{s2:const_equipment}
\end{align}

In many surgeries, the main surgeon does not need to be present for the entire durations. Consequently, some surgeons may have dual occupancies, meaning that they can have two ongoing blocks in two different rooms that overlap with each other in time. To account for this, we introduce a new binary variable 

\begin{tabular}{ll}
    $v^{i,k}_{t,h,r} \in \{0,1\}$: &\text{ whether surgery type $i$ is ongoing and surgeon $k$ is present} \\
    &\text{at time $h$ on day $t$ in room $r$.} 
\end{tabular} 

\noindent Let $d_{i,k} \le d_i$ denote the duration of surgery type $i$ for which surgeon $k$ must be present. The following set of constraints then guarantee that a surgeon should only be present for the duration that they are needed for the surgery: 
\begin{align}
& d_{i,k} \bigl(v_{t,h,r}^{i,k} - v_{t,h-1,r}^{i,k}\bigr) \le \sum_{h'=h}^{h+d_{i,k}-1} v_{t,h',r}^{i,k}, \nonumber\\
& \qquad \forall k \in \K,\ i \in \I_k,\ t \in \T_w,\ h \in \mathcal{H},\ r \in \R, \\
& \sum_{t \in \T_w} \sum_{r \in \R} \sum_{h \in \mathcal{H}} v^{i,k}_{t,h,r} = d_{i,k}, \nonumber\\
& \qquad \forall k \in \K,\ i \in \I_k, \\
& \sum_{r \in \R} \sum_{i \in \I_k} v_{t,h,r}^{i,k} \le 1, \nonumber\\
& \qquad \forall k \in \K,\ t \in \T_w,\ h \in \mathcal{H}, \\
& v_{t,h,r}^{i,k} \le x_{t,h,r}^{i,k}, \nonumber\\
& \qquad \forall k \in \K,\ i \in \I_k,\ t \in \T_w,\ h \in \mathcal{H},\ r \in \R, \label{s2:surgeon_surgery_duration}\\
& x_{t,h,r}^{i,k} - x_{t,h-1,r}^{i,k} \le v_{t,h,r}^{i,k}, \nonumber\\
& \qquad \forall k \in \K,\ i \in \I_k,\ t \in \T_w,\ h \in \mathcal{H},\ r \in \R. \label{s2:surgeon_present_start}
\end{align}
The first three constraints are analogous to the surgery operational constraints discussed above. Specifically, they make sure that the surgeon is present for a consecutive $d_{i,k}$ amount of time and the surgeon is only present in one room at any given time.  
Additionally, \eqref{s2:surgeon_surgery_duration} links surgeon presence to surgery occurrence, ensuring that the surgeon should only ever be present when the surgery is ongoing. Constraint \eqref{s2:surgeon_present_start} further assumes that the surgeon must be present at the beginning of a surgery. 
This enables dual occupancy blocks to be assigned to surgeons. 

Finally, we describe how $\T_{i}^{t_0}(t)$ in the objective is constructed. As noted earlier, this set intuitively captures all the days on which if surgery $i$ had occurred, the patient would still be in hospital at time $t$. 
Since the first day of the month may fall on different weekdays across months, the set $\T_{i}^{t_0}(t)$ also changes across months. For example, if $t_0=5$, namely the first day of the month is Friday, then the first Friday is before the first Monday, making Friday fall in $ \T_{i}^{5}(1)$ if surgery $i$ has length of stay of more than 3 days. Conversely, if the first day is a Monday (i.e., $t_0 = 1$), then the first Friday would never be in $ \T_{i}^{1}(1)$ because the first Friday would be after the first Monday chronologically.
To account for the calendar-induced variation, we consider the worst case across all possible orders of weekdays.
Without loss of generality, let $\T_w = \{1,2,3,4,5\}$ and recall $t_0$ is the first weekday of the month, then  
\begin{align*}
    \T_{i}^{t_0}(t) = [\max(\tilde t-\ell_i+1, t_0) : \tilde t] \cap \T_w, \\
    \text{where } \tilde t = \begin{cases}
        t & \text{ if } t \ge t_0, \\
        t+7 & \text{ if } t < t_0.
    \end{cases} 
\end{align*}
\subsection{Online Surgery Scheduling}\label{sec:stage3}
\begin{figure}[h!]
    \centering
    \includegraphics[width=0.8\linewidth]{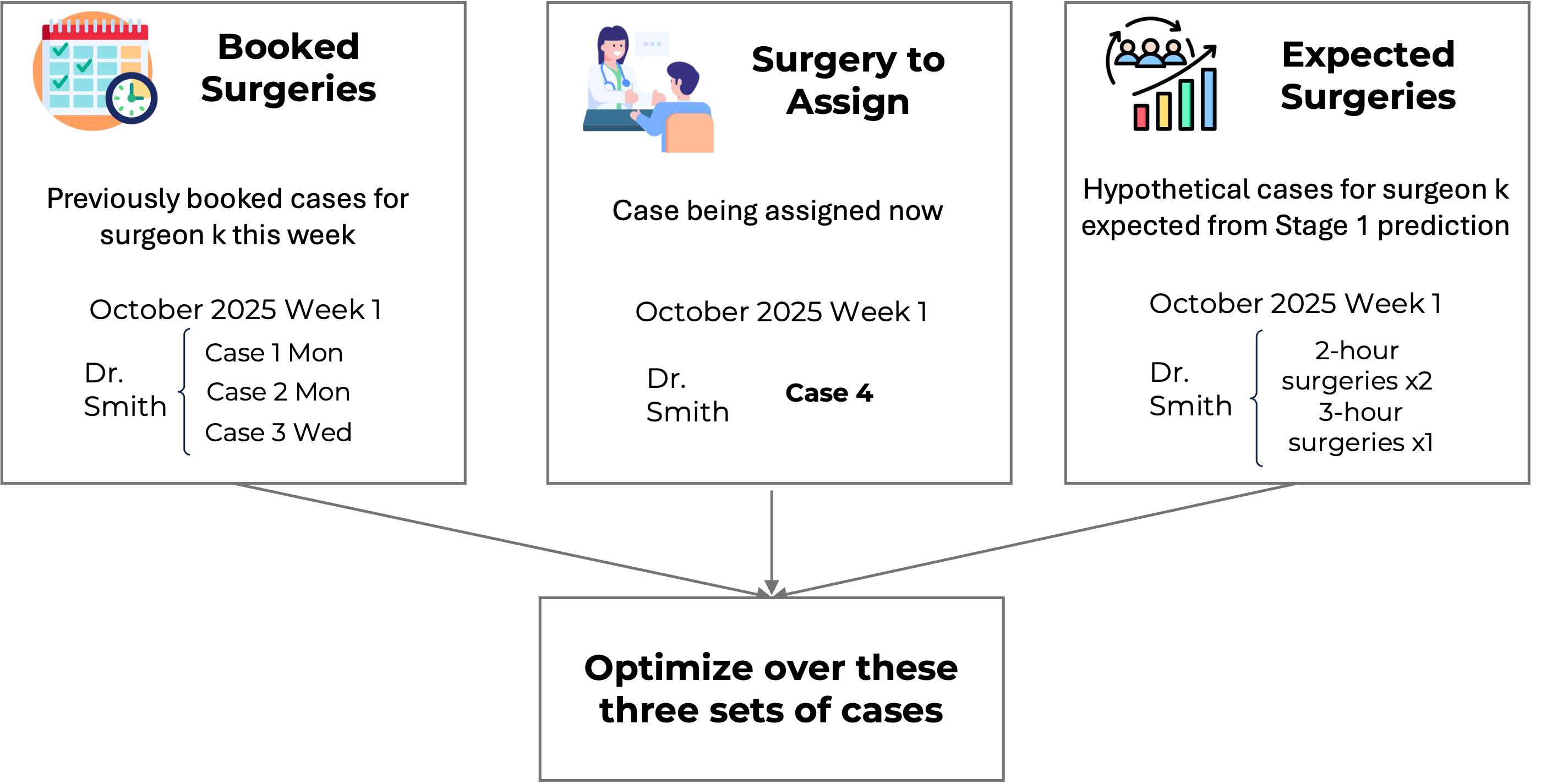}
    \caption{Online Surgery Assignment Pipeline}
    \label{fig:stage3_pipeline}
\end{figure}

In the third stage, as individual surgery requests arrive, they are assigned subject to the optimal block schedules obtained in Stage 2. We assume that surgical case scheduling occurs sequentially in the weeks leading up to the surgery date, and the surgery request comes with a fixed performing surgeon and a target week in which it needs to occur. 
Additionally, we assume that once a surgery is scheduled, its date is fixed, but the start time may be adjusted anytime before the surgery date.
For each case $c_0$ and its performing surgeon $k_0$, let $w_{c_0}$ denote its feasible week. Let $P(w_{c_0})$ denote all the surgeries of the surgeon $k_0$ that have been previously booked to this week. We adaptively reassign all surgeries $c$ in $P(w_{c_0})$ allowing their times to vary within the day that they were previously assigned to. 
In addition to previously assigned cases, future demands should also be taken into account when assigning a given case. We then proxy for surgeon $k_0$'s future demand using the output $\mathbf{D}_{k_0}^w$ from stage 1. 
Let $F_i^0$ denote the set of expected future demand of surgeries of type $i$ at the time of assigning case $c_0$.  
Specifically, if the observed number of surgeries of type $i$ in $P(w_{c_0})$ has not reached the predicted demand $D_{i,k_0}^w$, we add the remaining surgeries of the same type in $F_i^0$, assuming that the remaining number of such surgeries will need to be scheduled for the same week in the future. On the other hand, if the observed number of surgeries of type $i$ has already exceeded the predicted demand $D_{i,k_0}^w$, we assume there will be no more surgery of this type and will not add anything to  $F_i^0$. Therefore, at each iteration, the set of surgeries to be assigned include 
$$
\mathcal{C} = \underbrace{P(w_{c_0})}_{\text{booked surgeries}} \cup \underbrace{\{c_0\}}_{\text{current surgery}} \cup \underbrace{\bigcup_i F_i^0}_{\text{expected surgeries}}.
$$
The first two terms are real cases, while the last term is the set of hypothetical expected cases used to avoid overly greedy assignment.  Figure \ref{fig:stage3_pipeline} outlines the pipeline at each iteration when a new surgery comes in.

Note that OR blocks have been decided in Stage 2, so $z^g_{t,h,r}$ are now parameters using the output of Stage 2. The variables are then reduced to 

\begin{tabular}{ll}
    $x_{t,h,r}^{c} \in \{0,1\}$: &\text{whether surgery case $c$ is ongoing in room $r$ on day $t$ at hour $h$,} \\
    $w_{t,r}^k \in \{0,1\}$: & \text{whether surgeon $k$ ever uses room $r$ on day $t$}.
\end{tabular}

\noindent The indices are given by 
\begin{align*}
    &c \in \mathcal{C}  : \text{ surgery cases}, \\ 
    &k \in \mathcal{K}: \text{ surgeons}, \\
    &r \in \mathcal{R}: \text{ operation rooms}, \\ 
    &g \in \mathcal{G}: \text { specialties used for block assignment}, \\
    &t \in \T: \text{ 3-month horizon},\\
    &h \in \mathcal{H}: \text{ time of the day in 15-minute units}.
\end{align*}
The difference in variables from Stage 2 is that the surgery assignment is now on the case level denoted by $c$ instead of on the aggregated duration-type level denoted by $i$. The operational constraints follow from the Stage 2 formulation replacing $x^{i,k}_{t,h,r}$ with $x^{c}_{t,h,r}$. Since $z^g_{t,h,r}$ are now parameters, constraints assigning $z^g_{t,h,r}$ are omitted. Since the assignment is made for the next 3 months, the ordering in days is deterministic, the census constraint becomes 
\begin{align}
    \min_{\mathbf{x}} \quad & \Omega \\
    \text{s.t.} \quad &\Omega \ge \sum_{c \in \mathcal{C}} \sum_{t'= t-\ell_c+1}^t \sum_{r \in \R} \sum_{h \in \mathcal{H}} \frac{x_{t',h,r}^c}{d_c} \quad \forall t \in \mathcal{T}. \label{s3:census}
\end{align}
However, on the individual level, lengths of stay tend to vary considerably across patients, depending on surgery complications and patient baseline characteristics. Appendix \ref{app:pro} presents the probabilistic robust formulation of addressing uncertainty in length of stay following \cite{pro_thesis}.

\section{Computational Results}\label{sec:results}
In this section, we demonstrate the benefits of our three-stage optimization approach on block allocation, maximum census, and number of block releases.

\subsection{Department Settings:} 
The experiments in this section are conducted using data from an orthopedic institute in a large U.S. hospital. There are 10 operating rooms, 40 surgeons, 5 types of limited equipment, and hundreds of surgeries to schedule per week. Currently, 25 surgeons hold a block on their own. Surgeons in the Podiatry specialty share blocks on the specialty level. The rest of the surgeons may use open blocks. ORs are open for elective surgeries from 7:00 to 17:45, leading to 43 15-minute units in a day. 

\begin{figure}[h!]
        \centering
        \begin{subfigure}[b]{0.45\textwidth}
        \includegraphics[width=\linewidth]{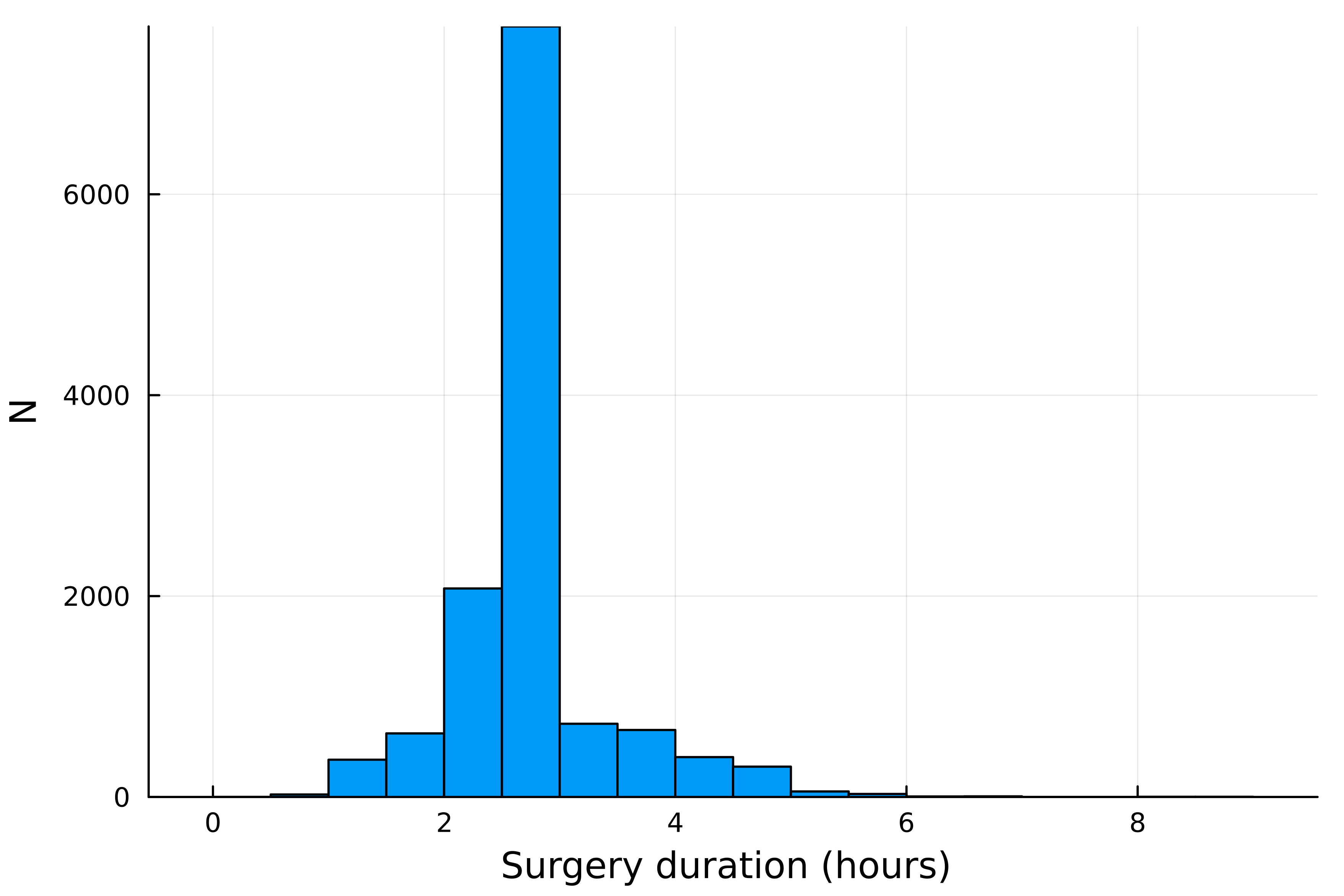}
        \end{subfigure}
        \begin{subfigure}[b]{0.45\textwidth}
        \includegraphics[width=\linewidth]{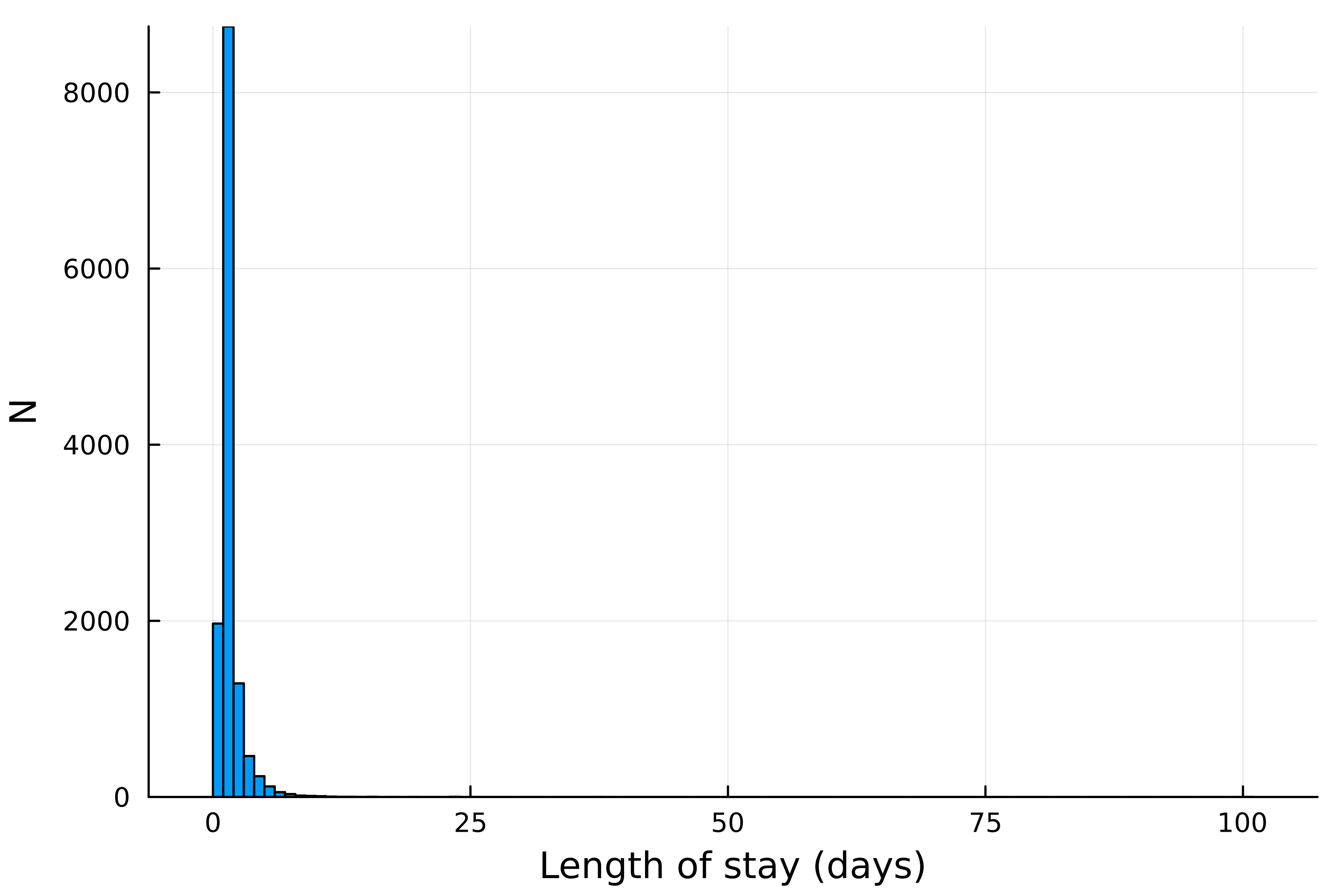}
        \end{subfigure}
        \caption{Distribution of surgery durations and lengths of stay}        \label{fig:duration_LOS_dist}
\end{figure}

Elective surgeries at the institute range from 15 minutes to 8 hours with an average of  2.5 hours and standard deviation of 0.64 hours. These patients on average stay 1.2 days post-surgery. Figure \ref{fig:duration_LOS_dist} plots the distributions of surgery durations and lengths of stay using data from 2022-2024. Note that length of stay has a severely right-skewed distribution, which motivates the usage of a probabilistic uncertainty set. 

\subsection{Implementation Details}

\noindent \textit{Software Implementation.} 
All models are implemented using the JuMP package in Julia programming language and are solved by the Gurobi solver. 

\noindent \textit{Implementation Setup.} 
We sequentially apply and evaluate our three-stage framework on three quarter-level planning horizons: Oct--Dec 2024, Jan--Mar 2025, and Apr--Jun 2025. 
For each planning horizon, we use the three months immediately preceding the planning quarter as a validation set to calibrate the over-allocation weighting parameters $\omega$ and uncertainty set parameters $p$ and $\beta$ in the demand uncertainty set. 
Specifically, to plan for Oct--Dec 2024, we start by solving the Stage 1 demand estimation problem with a grid search over $\omega \in \{0.8, 0.9, 1.0\}$, $p \in \{50, 60, 70, 80, 90\}$ and $\beta \in \{0.5, 0.6, 0.7, 0.8, 0.9\}$ using data through June 2024. 
The triple that minimizes the worst-case $\ell_1$ deviation $\mathbf{d}^\top(\mathbf{N}^w_m - \mathbf{D}^w)_+ + \omega \mathbf{d}^\top(\mathbf{D}^w - \mathbf{N}^w_m)_+$ between predicted and observed demand in the Jul--Sep 2024 validation set is selected. 
The selected $(p, \beta, \omega)$ are then fixed to resolve the Stage 1 problem, now using data through September 2024. Blocks for Oct--Dec 2024 are subsequently allocated via the Stage 2 formulation using these demand estimates as input. The selected $p, \beta,\omega$ for Oct-Dec 2024, Jan-Mar 2025, and Apr-Jun 2025 are (60, 0.6, 0.8), (70, 0.5, 0.9), and (70, 0.6, 1.0) respectively. Finally, the Stage 3 online surgery scheduling is run on cases in Oct--Dec 2024 taking these allocated blocks as input. In this stage, we assume that elective cases may be rescheduled to another day within the same week as the date observed in the historical data. 
Each subsequent quarter follows the same pattern: the validation set rolls forward, parameters are re-calibrated on the most recent data, and the optimized block allocation is applied to the next three-month period.


\noindent \textit{Evaluation.} 
We then retrospectively identify elective surgeries that happened in the three-month period and assign them using these allocated blocks, following the order that they were originally scheduled. The assignment is evaluated on over- and under-allocation of blocks, unused block time, unused open time, and  quarterly maximum census. 

\subsection{Results}

\subsubsection{Block Allocation Efficiency}

\begin{figure}[h!]
         \centering
        \begin{subfigure}[b]{0.65\textwidth}
        \centering
        \includegraphics[width=\linewidth]{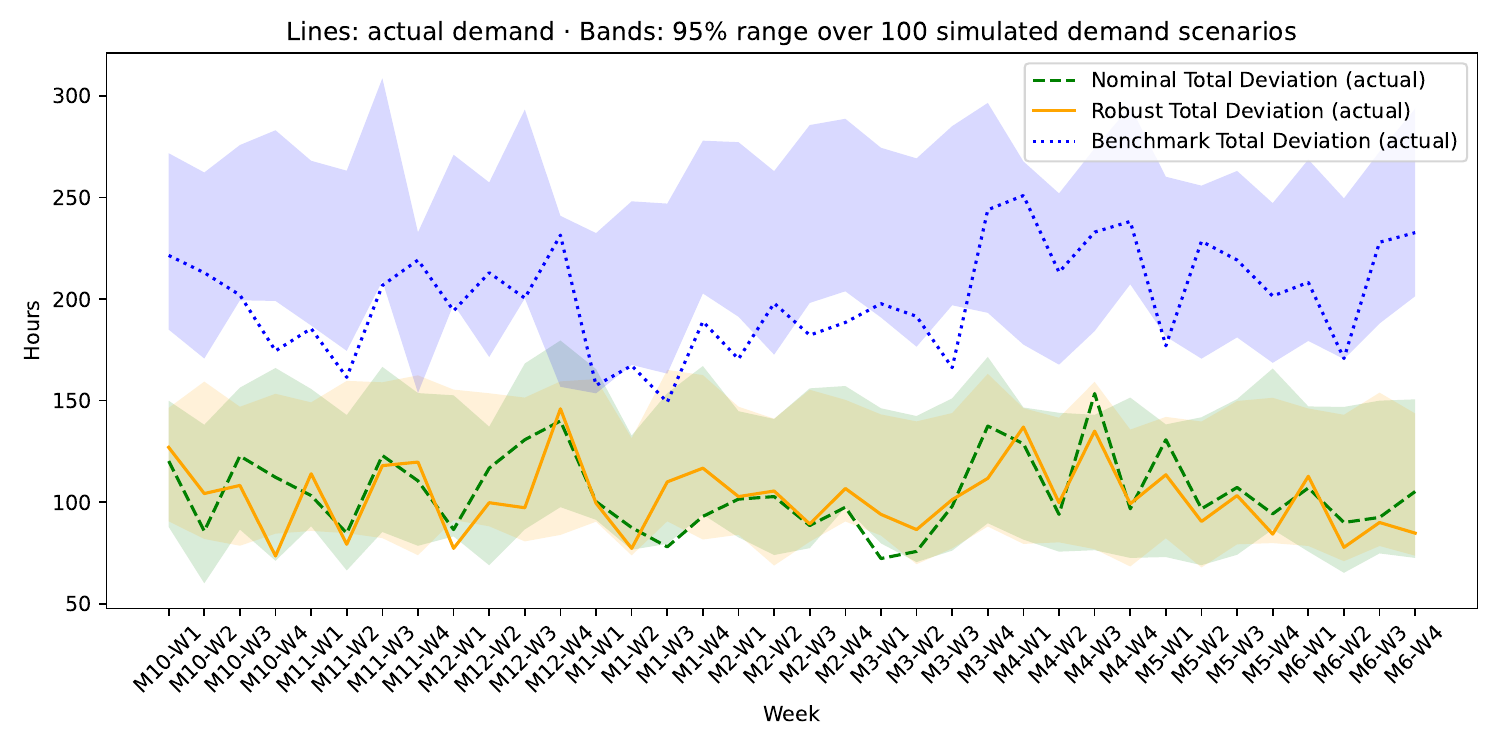}
        \caption*{\footnotesize A. Total Deviation}
        \end{subfigure}
        \begin{subfigure}[b]{0.65\textwidth}
        \centering
        \includegraphics[width=\linewidth]{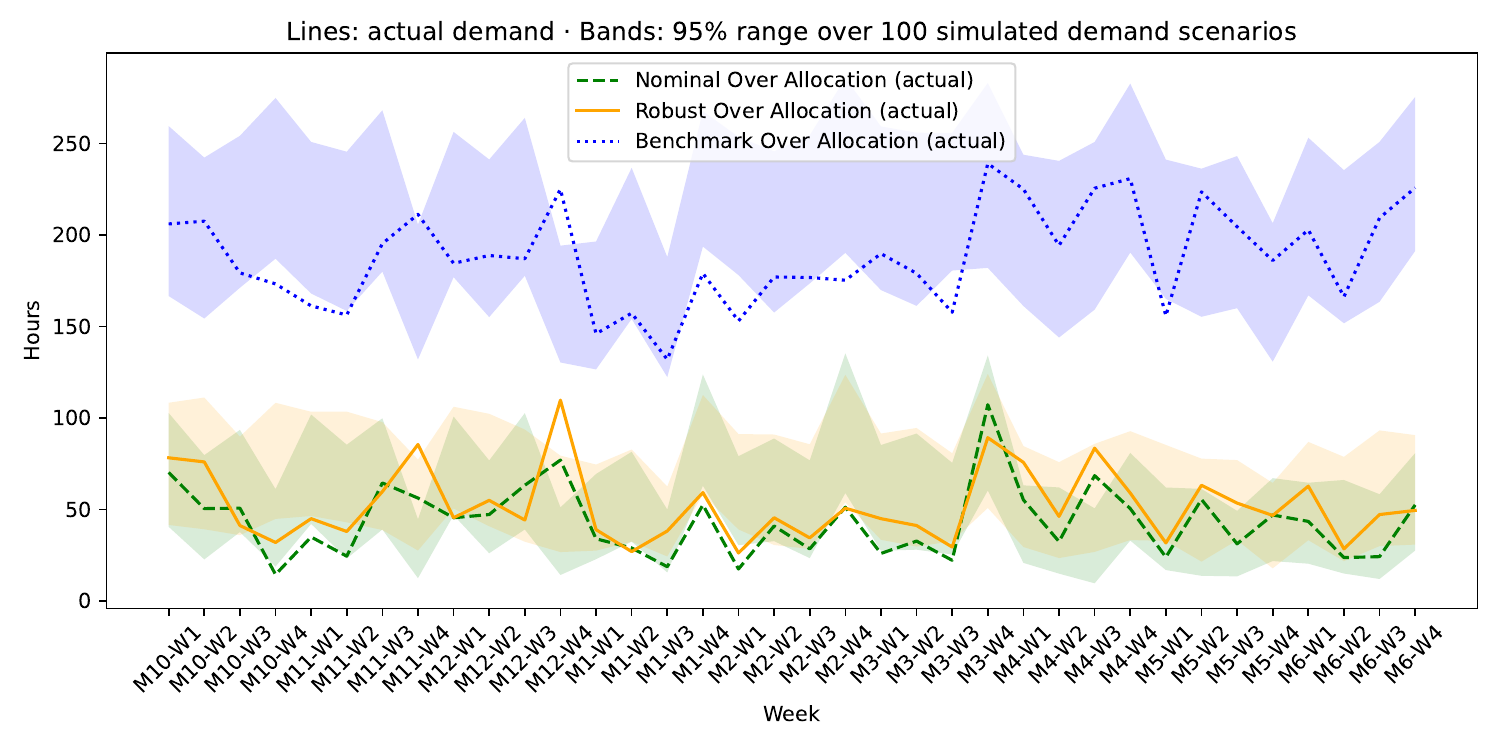}
        {\footnotesize B. Over-Allocation of Block Time}
        \end{subfigure}
        \begin{subfigure}[b]{0.65\textwidth}
        \centering
        \vspace{2mm}
        \includegraphics[width=\linewidth]{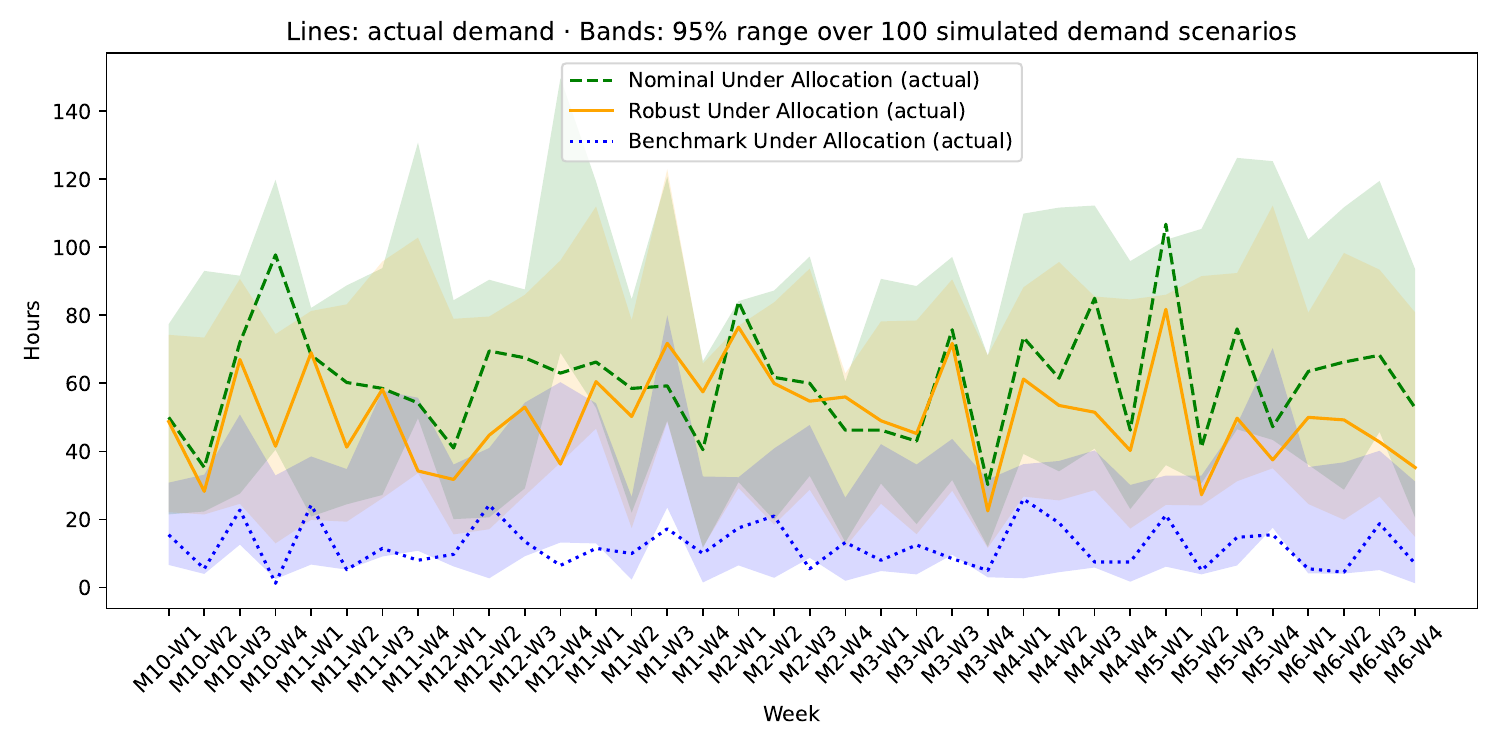}
        {\footnotesize C. Under-Allocation of Block Time}
        \end{subfigure}
        \vspace{5mm}
        \caption{Difference between Weekly Block Time and Surgery Demanded}  
        \label{fig:total_deviation}
        { \footnotesize \raggedright \noindent Each panel's solid lines plot the weekly total deviation, over-allocation, and under-allocation across 9 months of the planning horizon. The shaded bands plot 95\% range over 100 simulated demand scenarios.}
\end{figure}

{
To evaluate the quality of the demand prediction and block allocation, we sum the deviation between each surgeon's allocated block time and realized surgery time in each week. Figure~\ref{fig:total_deviation} plots the weekly total deviation (Panel A), over-allocation (Panel B), and under-allocation (Panel C) under the nominal and robust approaches and the hospital's benchmark blocks, for every full week from October 2024 to June 2025. The lines correspond to the deviation under the realized demand and the shaded bands show the 95\% percentile band over 100 simulated demand scenarios. Appendix \ref{sec:sim} describes the simulation process.

Our framework improves on the benchmark blocks. Under realized demand, the robust approach reduces average weekly total deviation by 48\% relative to the benchmark blocks and reduces the worst-case weekly total deviation from 251 hours under the benchmark blocks to 146 hours, a 41\% reduction, with reductions in every quarter ranging from 37\% to 52\%. Moreover, our approaches outperform the benchmark in all weeks in total deviation, and their simulated bands lie almost entirely below the benchmark band, indicating that the gain persists under possible demand fluctuations. 
Panel B shows that the improvement comes primarily from reducing over-allocation. The robust approach reduces average weekly over-allocation by 72\% and the worst-case weekly over-allocation falls from 239 to 109.75 hours (54\%).  Panel C shows the corresponding trade-off in under-allocation. The robust approach increases the worst-case under-allocation from 26.1 hours to 81.75 hours. The benchmark rarely under-allocates because it allocates more block time than surgeons use, whereas our approaches reduce excess blocks and accommodate occasional demand spikes in open blocks. Intuitively, our algorithm cuts blocks that would otherwise go unused or be released at the last minute, and reassigns the occasional overflow surgery to open blocks.

Most of the average gain relative to the benchmark comes from the optimization itself. On average, the nominal and robust approaches perform similarly in total deviation. However, the value of the robust demand estimate appears in the worst cases. The robust approach protects better against demand spikes. Relative to the nominal approach, the robust approach reduces the worst-case weekly total deviation from 153 to 146 hours (4.5\%) under realized demand. 
This benefit is concentrated in under-allocation. The robust approach reduces the worst-case weekly under-allocation from 106.75 to 81.75 hours (23.4\%) without meaningful differences in worst-case over-allocation. 
Across simulated scenarios, the nominal approach also consistently leads to higher peaks in all three metrics. 
}

Having established that our block allocation aligns well with realized surgeon demand, we now evaluate how effectively the online scheduling leverages these blocks.
To this end, we compare unused block time and unused open time under our Stage 2+3 assignment, our Stage 3 assignment under the current block schedule, and the benchmark assignment  in Table \ref{tab:wasted_block_time}. Unused block time is defined as block time allocated to individual surgeons or specialties, but unused for their surgeries in the final surgery assignment. This time should be minimized, as unused allocations either become unused or get released one to two days ahead for other surgeons to use, which also reduces operational flexibility. The Panel A average $\Delta$ therefore reports the percentage reduction in unused block time. 

Unused open time is defined as open block time that is not being used in the final surgery assignment. Unused open time is desirable: it represents identifiable, unallocated capacity that can inform strategic decisions such as creating new surgical blocks, hiring additional surgeons, or expanding service lines. The Panel B average $\Delta$ therefore reports the percentage increase in unused open time.  Across all three quarters analyzed, the Stage 2+3 approach consistently improved unused block time by more than 70\% compared to the observed benchmark assignment.
Moreover, this unused block time is now converted to unused open time in our Stage 2+3 assignment, generating more than 180\% more available hours per quarter that can be allocated to new surgical blocks and emerging physician scheduling needs. These results indicate that the three-stage optimization approach not only eliminates inefficient block allocations but also creates possibility for surgical program expansion. 
It is also worth noting that Stage 3 alone under the existing benchmark blocks leads to a small 1.35\% increase in unused block time, validating the superiority of the Stage 2+3 methodology, with consistently lower unused block time and higher available capacity across all quarters analyzed. This suggests that optimizing blocks in Stage 2 provides both operational efficiency gains and possibility for capacity expansion.
Finally, the last panel shows under the benchmark schedule, a larger number of surgeries are performed outside of assigned blocks, meaning that they require  block time to be released. In the benchmark schedule, this is measured as the number of elective surgeries that happened at a time when the performing surgeon did not have an on-going block. In the optimal schedule, this is measured as the number of surgeries that could not be feasibly placed in the performing surgeon's blocks. In contrast, the optimal solution substantially reduces these out-of-block surgeries, decreasing them from 61 to 18 in Oct–Dec 2024 and 41 to 19 in Apr–Jun 2025. Note that without changing blocks, optimizing the surgery assignment in Stage 3 alone yields meaningful reduction in out-of-block surgeries. 
Finally, allowing up to 5 changes in surgeon workdays per week leads to an additional 6\% reduction in the number of out-of-block surgeries, as compared to the optimal solution without any relaxation in workdays, as shown in the last column of Table \ref{tab:wasted_block_time}. 

\begin{table}[h!]
    \centering
    \begin{tabular}{l}
    \includegraphics[width=\linewidth]{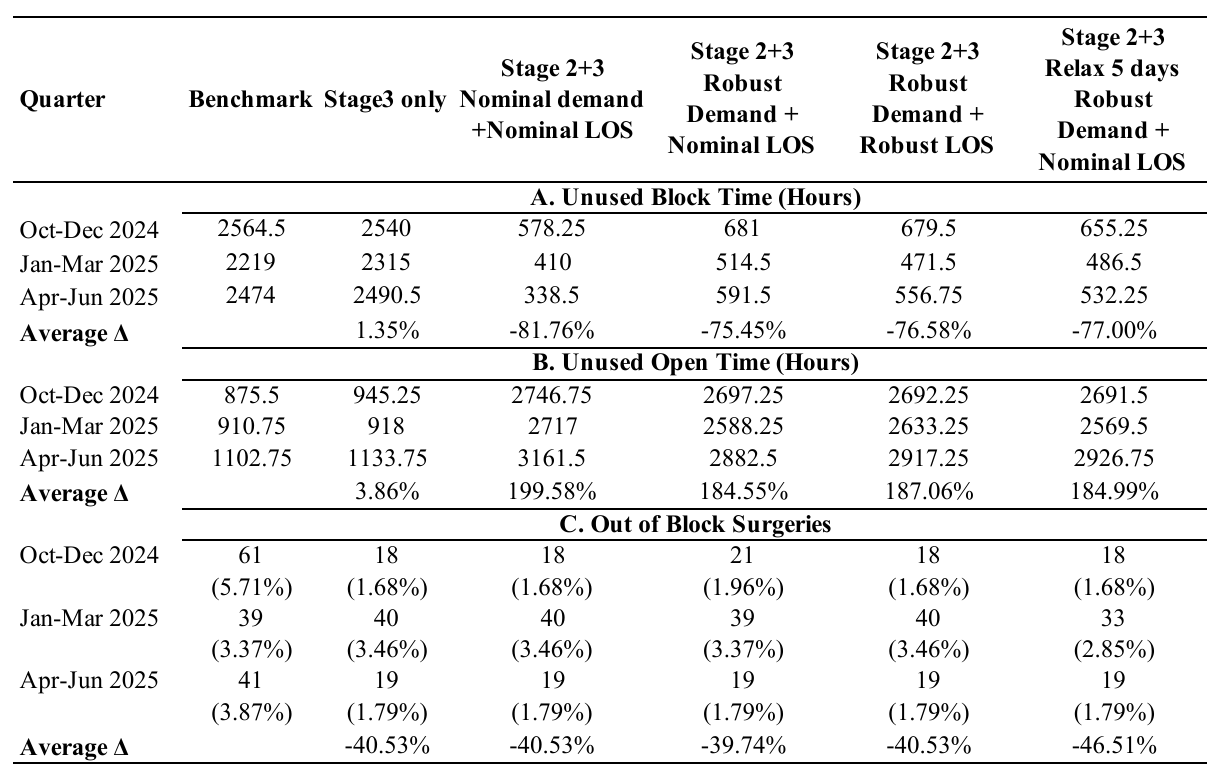}
    \end{tabular}
    \caption{ Unused Block Time and Unused Open Time }
    {\footnotesize Lower unused block time and fewer out-of-block surgeries are desirable, so negative $\Delta$'s indicate improvements in Panels A and C. Higher unused open time is desirable, so positive $\Delta$ indicates an improvement in Panel B. The percentages in parentheses report the counts of out-of-block surgeries as percentages of total number of surgeries. }
    \label{tab:wasted_block_time}
\end{table}

\begin{figure}[h!]
         \centering
        \begin{subfigure}[b]{0.65\textwidth}
        \centering
        \includegraphics[width=\linewidth]{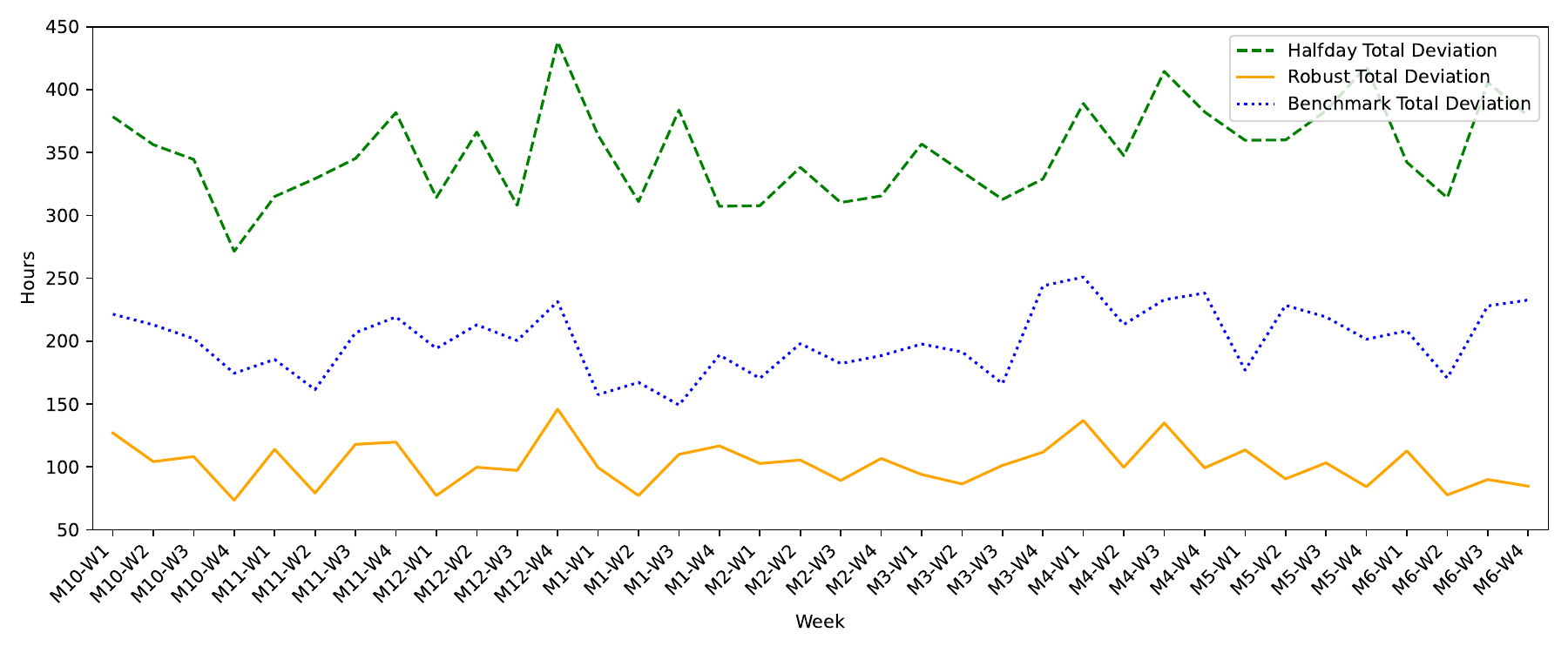}
        \caption*{\footnotesize A. Total Deviation}
        \end{subfigure}
        \begin{subfigure}[b]{0.65\textwidth}
        \centering
        \includegraphics[width=\linewidth]{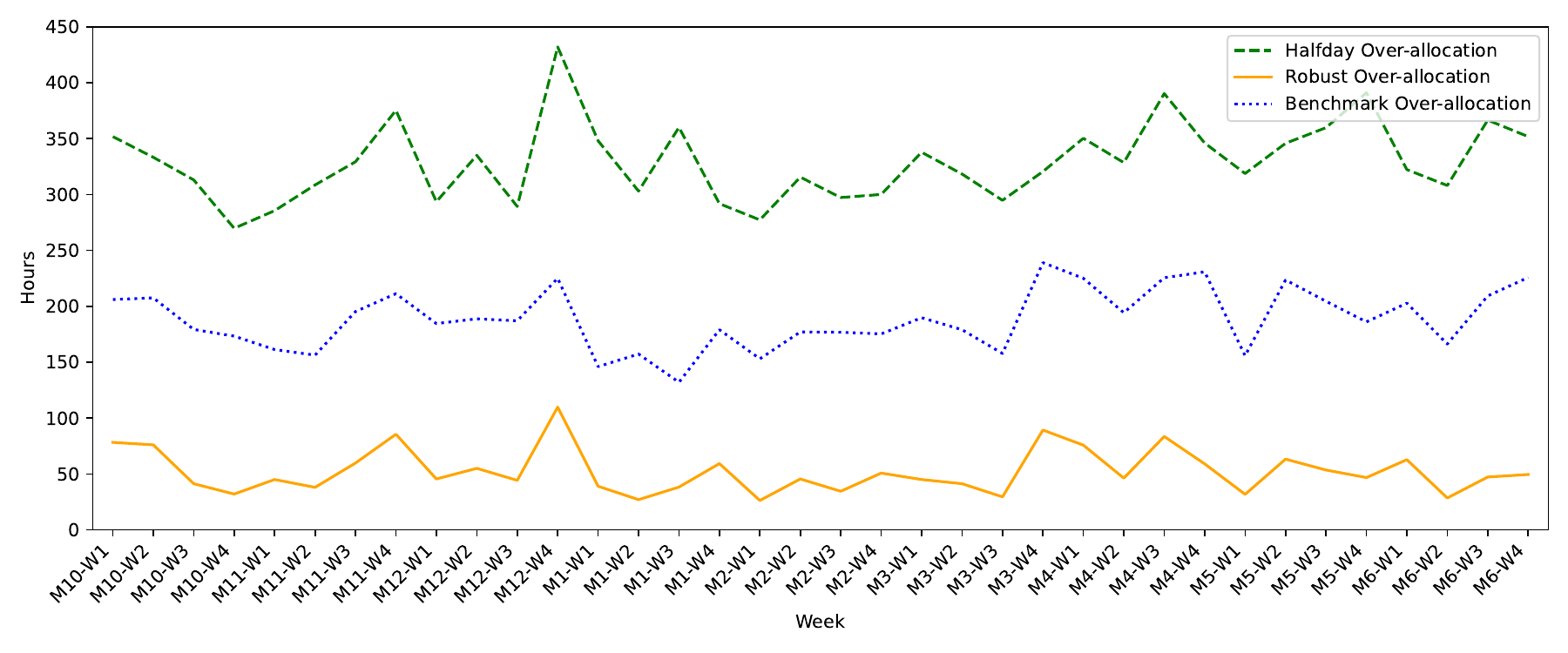}
        {\footnotesize B. Over-Allocation of Block Time}
        \end{subfigure}
        \begin{subfigure}[b]{0.65\textwidth}
        \centering
        \vspace{2mm}
        \includegraphics[width=\linewidth]{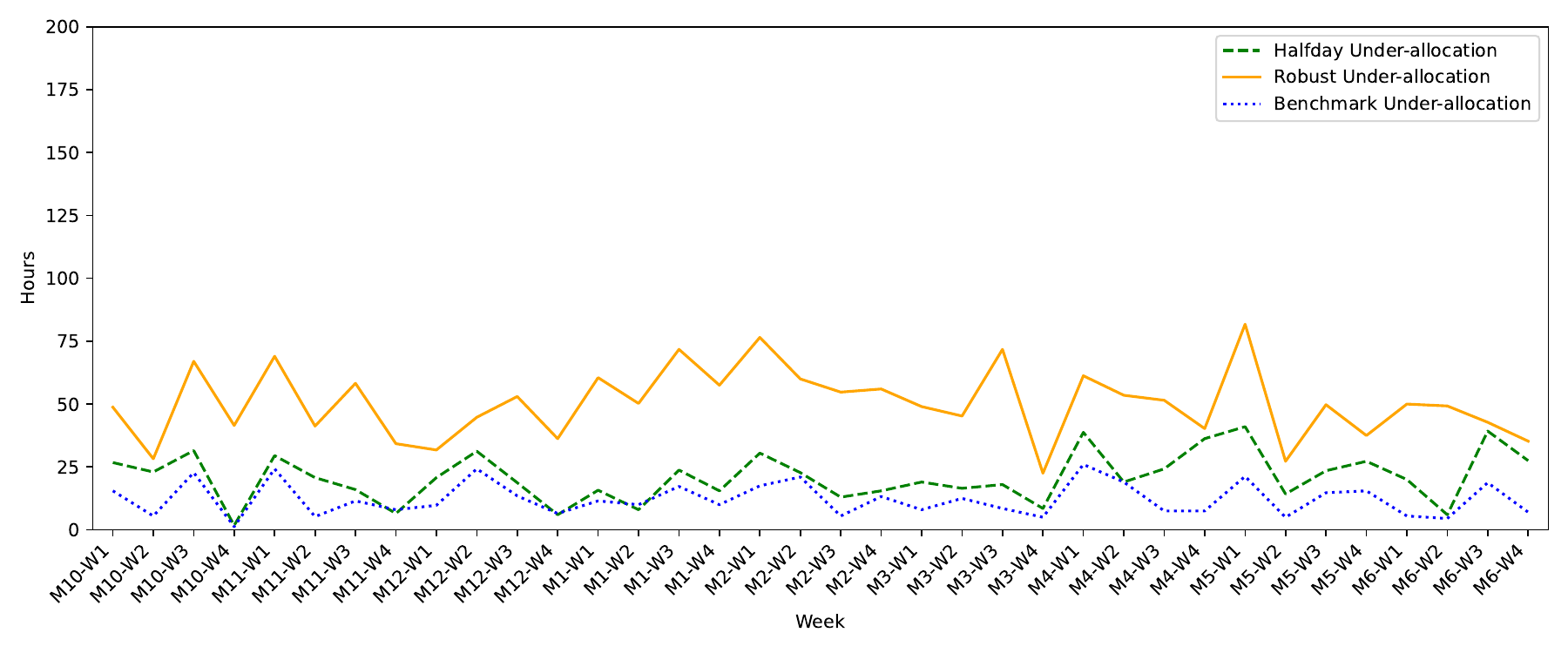}
        {\footnotesize C. Under-Allocation of Block Time}
        \end{subfigure}
        \vspace{5mm}
        \caption{Comparison with Fixed Half-day Blocks}  
        \label{fig:halfday_total_deviation}
        { \footnotesize \raggedright \noindent Each panel's solid lines plot the average weekly total deviation, over-allocation, and under-allocation across 9 months of the planning horizon.}
\end{figure}

Finally, we compare our block allocation algorithm with flexible start and end times against the block assignment formulation commonly used in the literature, which fixes block lengths to half-day or full-day increments \cite{agnetis2014decomposition, mip_block_1}. Figure $\ref{fig:halfday_total_deviation}$ compares block total deviation, over-allocation, and under-allocation under the proposed block allocation formulation and the fixed half-day block allocation formulation, with robust demand prediction. Formally, the block assignment variables $\bf z$ in Section \ref{sec:stage2} are replaced by 

\begin{tabular}{ll}
    $z^g_{t,1,r} \in \{0,1\}$: & \text{ whether group $g$ has a morning block in room $r$ on day $t$}, \\
    $z^g_{t,2,r} \in \{0,1\}$:  &\text{ whether group $g$ has an afternoon block in room $r$ on day $t$}.
\end{tabular}

\noindent Constraints linking surgery assignment and block assignment are given by 
\begin{align*}
& \sum_{(i,k):\, k \in \K_g} x^{i,k}_{t,h,r} \le z^g_{t,1,r}, \\
& \qquad \forall g \in \G,\ r \in \R,\ t \in \T_w,\ h \in [1,\lfloor \overline{h}/2  \rfloor], \\
& \sum_{(i,k):\, k \in \K_g} x^{i,k}_{t,h,r} \le z^g_{t,2,r}, \\
& \qquad \forall g \in \G,\ r \in \R,\ t \in \T_w,\ h \in [\lceil  \overline{h}/2 \rceil , \overline{h}].
\end{align*}
The remaining constraints follow from Section \ref{sec:stage2}. Figure \ref{fig:halfday_total_deviation} shows that fixed half-day blocks roughly double average total deviation and over-allocation, as compared to the benchmark block currently used at the institute, whereas the flexible block allocation reduces average total deviation by 48\% and over-allocation by roughly 72\%. This demonstrates the value of optimizing block start and end times rather than fixing them in advance.

\subsubsection{Maximum Census}

\begin{figure}[h!]
    \centering
    \includegraphics[width=\linewidth]{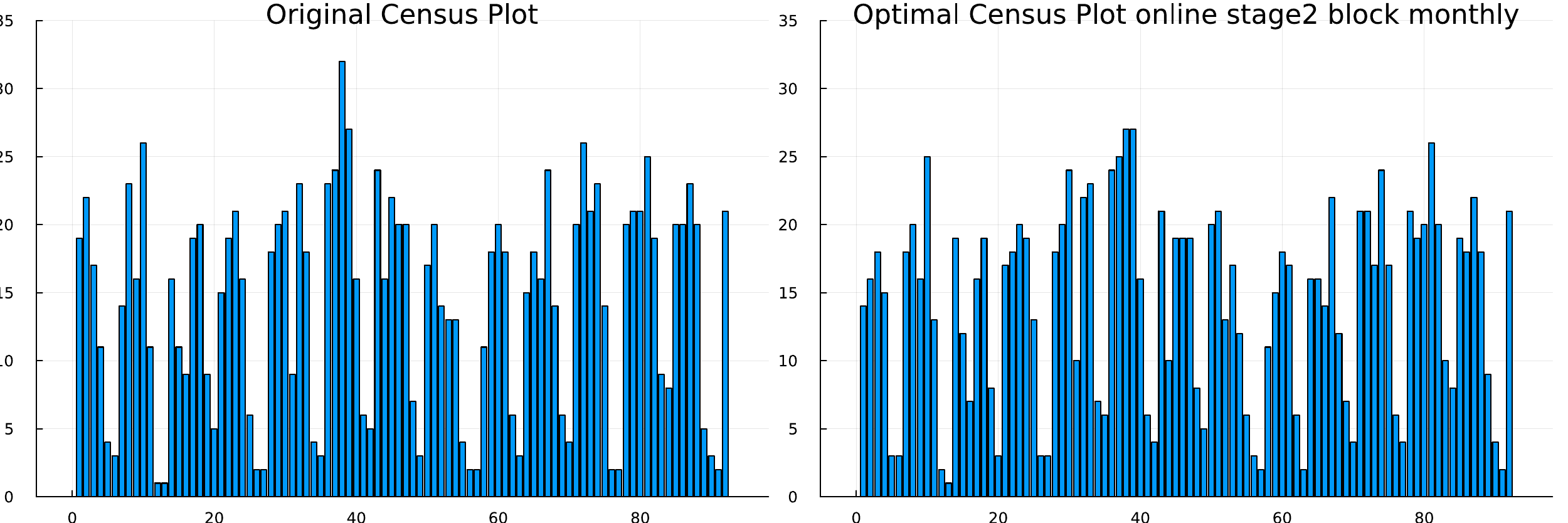}
    \caption{Census Comparison in Apr-Jun 2025}
    \label{fig:census_plot}
\end{figure}

Panel A of Table \ref{tab:max_census} reports the maximum inpatient census observed in each quarter under the benchmark schedule and the schedule produced by our proposed method. Across all quarters, the optimal schedule consistently reduces peak bed occupancy, indicating a more balanced temporal distribution of surgical activity and downstream bed demand. While the benchmark schedule results in a maximum census of 28, 28, and 32 patients in each quarter, the optimal schedule under our Stage 2+3 assignment lowers the peak to 28, 26, 28 patients in Oct–Dec 2024, Jan–Mar 2025, and Apr–Jun 2025, respectively. 
Despite the fact that Stage 3 alone has small impact on reducing unused blocks shown in Table \ref{tab:wasted_block_time}, optimizing the surgery assignment alone can yield an 8\% average improvement in maximum quarterly census. 
Moreover, accounting for uncertainty in demand improves maximum census from a 2.3\% average reduction to 6.8\%, and accounting for uncertainty in length of stay further improves this to a 9.1\% average reduction. 
This improvement is achieved without any meaningful tradeoff in unused block time or unused open time in Table \ref{tab:wasted_block_time}. 
Lastly,  allowing up to 5 changes in surgeon workdays also reduces out-of-block surgeries without hurting maximum census as shown in the last column. 
Panel B further shows the improvement in maximum census is achieved with no meaningful tradeoff on mean census. Consistently smaller standard deviations also demonstrate that the optimized block design and surgical scheduling lead to more balanced census spread. 
Figure \ref{fig:census_plot} shows the census distribution in Apr-Jun 2025 under the benchmark assignment and our optimal assignment, providing visual evidence of a more balanced census under our assignment.

\begin{table}[h!]
    \centering
    \begin{tabular}{l}
    \includegraphics[width=\linewidth]{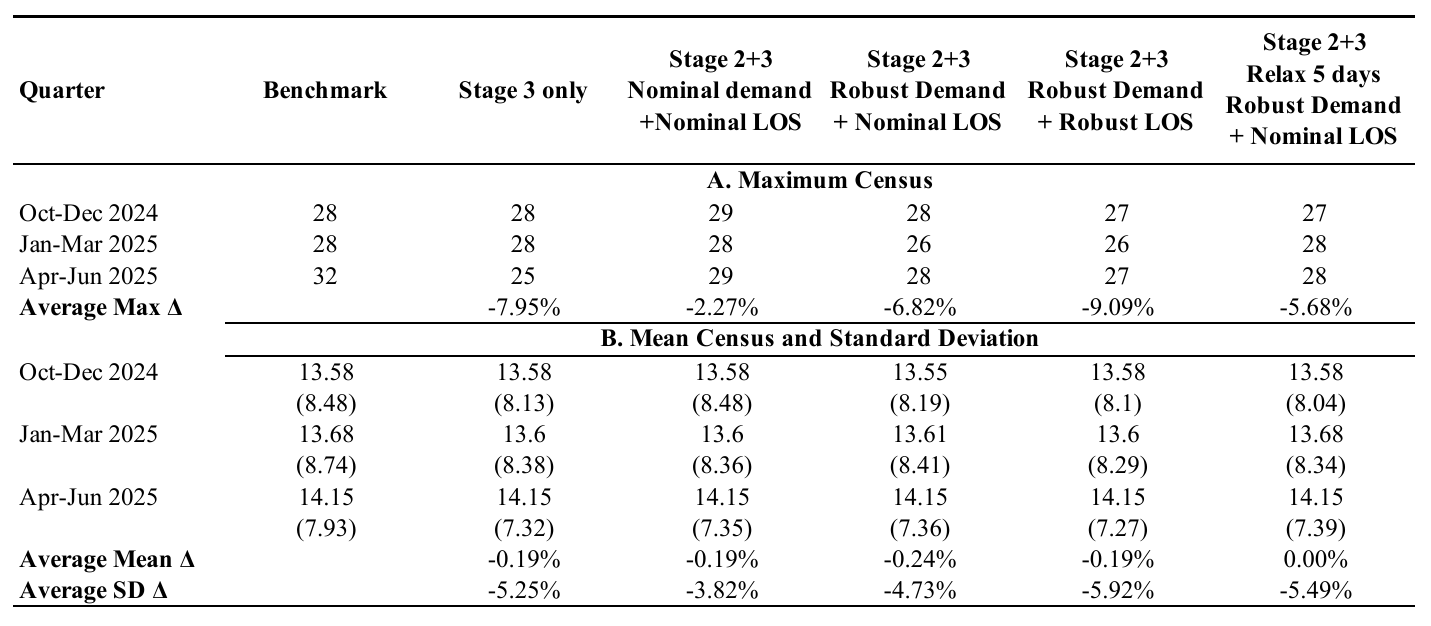}
    \end{tabular}
    \caption{Maximum Quarterly Census}
    {\footnotesize Panel A reports the maximum census in each planning horizon and Panel B reports the mean census with standard deviations included in parentheses. Average Max $\Delta$ measures the percentage change in maximum census as compared to the benchmark solution. A negative percentage means reduction in maximum census and a more balanced census, therefore is desirable.  Average Mean $\Delta$ and SD $\Delta$ measure the percentage change in mean census and its standard deviation respectively, as compared to the benchmark solution.  } 
    \label{tab:max_census}
\end{table}

\section{Managerial Implications}\label{sec:implications}
The empirical results of Section \ref{sec:results} carry direct implications for how hospital administrators design block schedules and evaluate scheduling tools. We organize these implications around six questions that administrators ask in practice, which are summarized in Table \ref{tab:managerial_implication}.

\begin{table}[h!]
    \centering
    \begin{tabular}{l}
    \includegraphics[width=\linewidth]{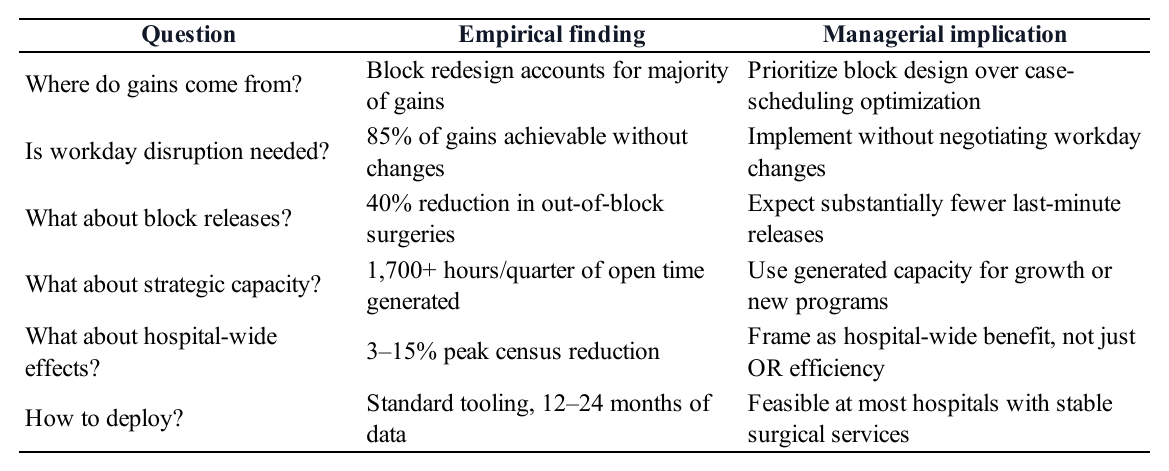}
    \end{tabular}
    \caption{Summary of Managerial Implications}
    \label{tab:managerial_implication}
\end{table}

\subsection{Where do the largest operational gains come from?}
The decomposition in Tables \ref{tab:wasted_block_time} and \ref{tab:max_census} isolates the contribution of each component of the framework. Two findings stand out.

First, integrated block design is the single largest source of block-usage efficiency gains. Optimizing surgery scheduling alone (Stage 3 applied to the existing block schedule) increases unused block time by 1.3\%. Adding integrated block design (Stage 2 + Stage 3) reduces unused block time by over 70\% and out-of-block surgeries by 41\%. The bulk of the operational improvement available to administrators comes from redesigning blocks rather than from optimizing case scheduling alone.


{
Second, most of the improvement is realized without disrupting surgeon workdays.  With fixed workdays, unused block time falls by 75\% and out-of-block surgeries by 40\%; allowing workday changes raises these to 77\% and 46\%, respectively. Fixed workdays therefore capture $75/77 \approx 98\%$ of the achievable reduction in unused block time and $40/46 \approx 85\%$ of the achievable reduction in out-of-block surgeries. Allowing workday changes does not improve peak census: the maximum census reduction is 6.8\% with fixed workdays and 5.68\% with workday changes. The marginal value of additional flexibility is therefore small, limited mainly to a further 7 percentage-point reduction in out-of-block surgeries.
}

\subsection{What is the operational meaning of the over-allocation reduction?}
The 54\% reduction in worst-case over-allocation and 70\% reduction in average over-allocation translate into concrete operational outcomes that administrators recognize. Over-allocation manifests primarily as block release events (the typical practice of releasing unused block time one to two days in advance for other surgeons to claim). Block releases are operationally costly: they require coordination across surgical services, generate friction with surgeons whose blocks are released, and produce unpredictable scheduling for OR staff. Moreover, sometimes a block may be released too late to be filled in with another surgery, creating also opportunity cost.

The framework's reduction in over-allocation directly reduces the number of release events. Hospital administrators should expect substantially fewer last-minute block releases under the framework, reducing coordination overhead and improving predictability for OR staff and surgeons alike.

\subsection{What does the unused-open-time conversion mean strategically?}
An important and perhaps unexpected finding is that the framework converts more than 1,700 hours per quarter of inefficiently allocated block time into available open time (capacity that is identifiably available for new uses). This is fundamentally different from leaving block time unused inefficiently: open time is a strategic asset. It can be allocated to newly recruited surgeons, existing surgeons whose practices are growing, and new service lines or specialty programs.

Across the three quarters analyzed, the framework generates approximately 2,500–3,000 hours per quarter of identifiable open time. Administrators planning surgical program expansion should recognize that block-schedule optimization can surface significant latent capacity without physical expansion of OR resources.

\subsection{Why does peak census fall, and what should administrators expect?}
The up to 15\% reduction in peak quarterly inpatient census results from temporally smoother distribution of surgical activity, achieved through the census-balancing objective in Stage 2 and the LOS-uncertainty-aware Stage 3 scheduling. This finding has implications beyond the OR itself.

Peak census drives bed-management pressure across the hospital. The peak reduction can translate into reduced rates of patient diversion, lower nursing overtime, fewer last-minute discharge pressures on inpatient units, and improved bed availability for emergency admissions. Administrators evaluating the framework should view the census reduction not as an isolated OR metric but as a hospital-wide operational benefit that affects bed managers, nursing leadership, and ED throughput.

\subsection{What is the implementation effort and where is the framework most applicable?}
The framework is implemented in Julia/JuMP with Gurobi and runs at deployment scale on standard hospital infrastructure. The data requirements are modest, including 12–24 months of historical surgery records with surgeon, procedure type, scheduled duration, observed duration, and length of stay, current block schedule and surgeon workday assignments, and equipment inventory and surgeon-level constraints.

The framework is most applicable to surgical services with recurring weekly block templates, stable surgeon roster over the planning horizon (3–6 months), predictable demand patterns with seasonal variation captured in 12–24 months of history, and elective surgery focus. 

Admittedly, this framework is less directly applicable to fully open-block hospitals where blocks are reassigned weekly or to surgical services with rapid surgeon turnover. In those settings, the Stage 2 block-design framework remains usable but Stage 1's data-driven uncertainty set requires adaptation.

\section{Conclusions}\label{sec:conclusion}
In this work, we develop a three-stage optimization framework for robust demand forecasting, block design and allocation that accounts for individual surgeries using predicted demand, and online optimal case scheduling. This framework addresses uncertainty in demand, surgery duration, and postoperative lengths of stay at different stages of the model to ensure a robust block and surgery assignment that maximizes block allocation and minimizes quarterly maximum census. Numerical experiments in a large urban hospital demonstrate up to 15\% reduction in maximum census, 48\% reduction in average block total deviation, and 70\% reduction in average block over-allocation without changing surgeon workdays. This approach also converts more than 70\% of inefficiently-allocated surgeon block time into available open capacity. This eliminates wasteful releases of block time with limited scheduling flexibility and creates actionable capacity for operating room expansion and new surgeon hiring.
These results suggest that integrated block design and allocation followed by online case optimization and coupled with uncertainty modeling can simultaneously improve operational efficiency and enable strategic growth. 

This study has the following limitations. First, the length-of-stay uncertainty is addressed at the case scheduling level in Stage 3, since LOS variation is driven primarily by individual patient characteristics. A prediction model identifying high-risk patients likely to have prolonged length of stay could further improve the Stage 3 census-balancing objective. Second, our current formulation addresses the uncertainty in surgery duration $d_i$ by partitioning surgeries by duration category. Extending the robust framework to address duration uncertainty directly, for instance via a probabilistic robust formulation that relaxes the equality constraint and accommodates the resulting nonlinear uncertainty, is a potential next step. Moreover, Stage 3's online surgery-scheduling problem is solved using our proposed optimization-based assignment rule. Future work includes comparing this approach against alternative online scheduling algorithms, such as other robust or stochastic online assignment policies, or learning-based approaches.
Lastly, the experiments were conducted on retrospective data. Additional experiments implementing the proposed algorithm in prospective data would further validate the model.

\bibliographystyle{ecta} 
\bibliography{reference}






\section{Appendix} 
\subsection{Empirical Evaluation of Tightness of Upper Bound in Lemma \ref{lemma1}}\label{app:UB} 
Table \ref{tab:gap_evaluate} compares the objectives obtained by the exact formulation and by the two-stage decomposition on a small-scale instance with three surgeons. Column 1 reports the objective under the LHS of \eqref{eq:lemma1}; Column 2 reports the Stage 1 objective of the robust demand prediction problem; Column 3 reports the Stage 2 objective; Column 4 is the sum of Stage 1 and Stage 2, which upper-bounds Column 1 by Lemma \ref{lemma1}. Across both the nominal and robust settings, the upper bound is within approximately 5–6\% of the exact objective. Note that even at this reduced problem size, the exact robust formulation does not reach proven optimality within a one-hour time limit. Column 1 therefore reports the range between the best lower bound and best incumbent solution returned by the solver at termination.

\begin{table}[h!]
    \centering
    \begin{tabular}{l}
    \includegraphics[width=0.8\linewidth]{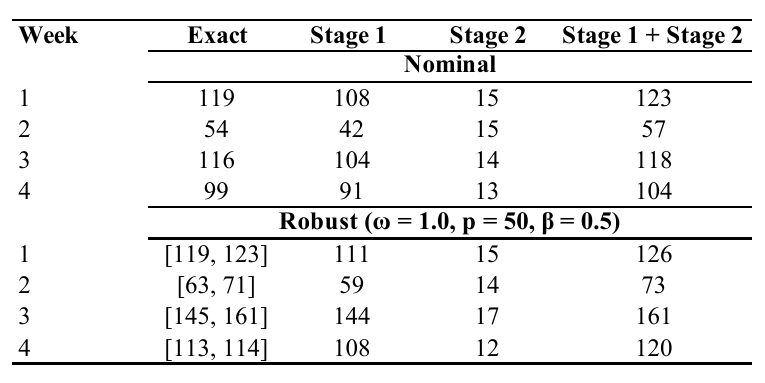}
    \end{tabular}
    \caption{Comparison between exact formulation and two-stage decomposition}
    \label{tab:gap_evaluate}
\end{table}

\subsection{Proof of Theorem~\ref{thm:deviation_bound}} \label{app:deviation_bound_proof}


\proof{Proof.}
When constraint \eqref{s2:const_demand} is satisfied and $\omega = 1$, by triangle inequality,
\begin{align*}
    & U(\mathbf{x}^w, \mathbf{d,N}_m^w) + O(\mathbf{x}^w, \mathbf{d,N}_m^w) \\
    &= \mathbf{d}^\top |\mathbf{N}_{m}^w - \mathbf{D}^w| \\
    &\le \mathbf{d}^\top |\mathbf{N}^w_{m-12} - \mathbf{D}^w|  + \mathbf{d}^\top |\mathbf{N}_{m}^w - \mathbf{N}_{m-12}^w| \\
    &=  \mathbf{d}^\top |\mathbf{N}_{m-12}^w - \mathbf{D}^w|  + S_m^w.
\end{align*}
Then $S^w_m \le S^w_{(q)} \implies U(\mathbf{x}^w,\mathbf{d,N}_m^w) + O(\mathbf{x}^w,\mathbf{d,N}_m^w  \le \mathbf{d}^\top |\mathbf{N}^w_{m-12} - \mathbf{D}^w|  + S^w_{(q)}$. Therefore, 
\begin{align}
& \mathbb{P}\Bigl( U(\mathbf{x}^w,\mathbf{d},\mathbf{N}_m^w) + O(\mathbf{x}^w,\mathbf{d},\mathbf{N}_m^w) \nonumber\\
& \qquad \le \mathbf{d}^\top |\mathbf{N}^w_{m-12} - \mathbf{D}^w| + S^w_{(q)} \Bigr) \nonumber\\
& \ge \mathbb{P}\bigl( S^w_m \le S^w_{(q)} \bigr).
\label{eq:bound_with_Sq}
\end{align}
Then it is left to bound $\mathbb{P}(S^w_m \le S^w_{(q)})$.

For a past month $\tilde m$, let
$$R_{\tilde m} = \#\{\tilde m'\in M_{\text{past}} \cup \{m\} \backslash \tilde m: S^w_{\tilde m'} < S^w_{\tilde m}\}$$
denote the number of months that are strictly smaller than $S^w_{\tilde m}$.
By definition of $S^w_{(q)}$, if the future deviation $S^w_{m} > S^w_{(q)}$, then at least $q$ of $\{S^w_{\tilde m}, \forall \tilde m \in M_{\text{past}}\}$ are no larger than $Z^w_{(q)}$. Therefore, $$
S^w_{m} > S^w_{(q)} \implies R^w_{m} \ge q.
$$
Similarly, $R^w_{m} \ge q$ indicates at least $q$ of $\{S^w_{\tilde m}, \forall \tilde m \in M_{\text{past}}\}$ are smaller than $S^w_{m}$, so the $q$-th smallest must be smaller than $S^w_{m}$. Then, 
$$
 R^w_{m} \ge q \iff S^w_{m} > Z^w_{(q)}. 
$$

Since $S^w_{\tilde m_1}, \hdots, S^w_{\tilde m_n}, S^w_m$ are exchangeable, the ranks
$\{R^w_{\tilde m}, \forall \tilde m \in M_{\text{past}}\} \cup \{R^w_m\}$ are identically
distributed. Then
\begin{align}
    &\mathbb{P}(R^w_{m} \ge q) \nonumber \\
    &= \frac{1}{n+1}\,\mathbb{E}\bigl[\#\{l \in M_{\text{past}} \cup \{m\} : R^w_{l} \ge q\}\bigr].\label{eq:prob_R>q}
\end{align}
For each $S^w_l$ among the $q$ smallest values of
$\{S^w_{\tilde m}, \forall \tilde m \in M_{\text{past}}\} \cup \{S^w_m\}$,
at most $q-1$ values are strictly smaller than $S^w_l$, so
$$
R^w_l \le q-1.
$$
Since there are $n+1$ random variables, at most $n+1-q$ of them have $R^w_l \ge q$, meaning
$$
\#\{l \in M_{\text{past}} \cup \{m\} : R^w_l \ge q\} \le n+1-q.
$$
Substituting into \eqref{eq:prob_R>q} gives
\begin{align}
    \mathbb{P}(S^w_{m} > S^w_{(q)}) = \mathbb{P}(R^w_{m} \ge q) \le \frac{n+1-q}{n+1}.
\end{align}
Then, 
$$
\mathbb{P}(S^w_{m} \le S^w_{(q)}) \ge \frac{q}{n+1}. 
$$
Combining with \eqref{eq:bound_with_Sq} yields 
\begin{align*}
& \mathbb{P}\Bigl( U(\mathbf{x}^w,\mathbf{d},\mathbf{N}_m^w) + O(\mathbf{x}^w,\mathbf{d},\mathbf{N}_m^w) \\
& \qquad \le \max_{m \in M_{\text{future}}} \mathbf{d}^\top |\mathbf{N}^w_{m-12} - \mathbf{D}^w| + S^w_{(q)} \Bigr) \\
& \ge \mathbb{P}\Bigl( U(\mathbf{x}^w,\mathbf{d},\mathbf{N}_m^w) + O(\mathbf{x}^w,\mathbf{d},\mathbf{N}_m^w) \\
& \qquad \le \mathbf{d}^\top |\mathbf{N}^w_{m-12} - \mathbf{D}^w| + S^w_{(q)} \Bigr) \\
& \ge \frac{q}{n+1}.
\end{align*}
Using the union bound, 
\begin{align*}
& \mathbb{P}\Bigl( \max_{m \in M_{\text{future}}} \bigl[ U(\mathbf{x}^w,\mathbf{d},\mathbf{N}_m^w) + O(\mathbf{x}^w,\mathbf{d},\mathbf{N}_m^w) \bigr] \\
& \qquad > \max_{m \in M_{\text{future}}} \mathbf{d}^\top |\mathbf{N}^w_{m-12} - \mathbf{D}^w| + S^w_{(q)} \Bigr) \\
& \le \sum_{m \in M_{\text{future}}} \Bigl( 1 - \frac{q}{n+1} \Bigr) \\
& = |M_{\text{future}}| \, \frac{n+1-q}{n+1}.
\end{align*}
Then, it follows that 
\begin{align*}
& \mathbb{P}\Bigl( \max_{m \in M_{\text{future}}} \bigl[ U(\mathbf{x}^w,\mathbf{d},\mathbf{N}_m^w)  + O(\mathbf{x}^w,\mathbf{d},\mathbf{N}_m^w) \bigr] \\
& \qquad \le \max_{m \in M_{\text{future}}} \mathbf{d}^\top |\mathbf{N}^w_{m-12} - \mathbf{D}^w| + S^w_{(q)} \Bigr) \\
& \ge 1 - |M_{\text{future}}| \, \frac{n+1-q}{n+1}.
\end{align*}
\Halmos

\subsection{Coverage of uncertainty set}\label{app:gurantee}
\subsubsection{Element-wise bounds}
Since we solve each week separately, we omit the week superscript $w$ to ease notation.
For a surgery type $(i,k)$ and any past month $\tilde m \in M_{\text{past}}$ with  $|M_{\text{past}}| = n$, let 
$$
Z_{i,k,\tilde m } = | N_{i,k,\tilde m } - N_{i,k,\tilde m -12}|. 
$$
Similarly, for a future month $m \in M_{\text{future}}$, let 
$$
Z_{i,k, m } = | N_{i,k, m } - N_{i,k, m -12}|. 
$$


\begin{theorem}[Element-wise coverage]\label{thm:element_coverage}
    For a surgery type $(i,k)$, if the random variables $Z_{i,k, m }$ in a future month $m$ and  $Z_{i,k,\tilde m }$ for $\tilde m \in M_{\text{past}}$ are exchangeable and  if the uncertainty parameter satisfies $\rho_{i,k} \ge Z_{i,k,(q)}$ where $Z_{i,k,(q)}$ is the $q$-the smallest of $\{Z_{i,k, \tilde{m}}, \forall \tilde{m} \in M_{\text{past}} \} $, then 
    \begin{align}
        \mathbb{P}\left( | N_{i,k, m } - N_{i,k, m -12}| \le \rho_{i,k} \right ) \ge \frac{q}{n+1}.
    \end{align}
\end{theorem}

\proof{Proof.}
Since 
$\{Z_{i,k,\tilde m}\}_{\tilde m \in M_{\mathrm{past}}} \cup \{Z_{i,k,m}\}$ are exchangeable.
The argument in the proof of Theorem~\ref{thm:deviation_bound}
uses only the exchangeability of $\{S^w_{\tilde m}\}_{\tilde m \in M_{\mathrm{past}}} \cup \{S^w_m\}$.
Applying it with $S$ replaced by $Z_{i,k}$ gives
\[
\mathbb{P}\big(Z_{i,k,m} \le \rho_{i,k}\big) \ge \frac{q}{n+1}.
\]
Since $\rho_{i,k} \ge Z_{i,k,(q)}$, then
$$
\{Z_{i,k,m} \le Z_{i,k,(q)}\} \subseteq \{Z_{i,k,m} \le \rho_{i,k}\}.
$$
Therefore, 
$$
\mathbb{P}(Z_{i,k,m} \le \rho_{i,k}) \ge \mathbb{P}(Z_{i,k,m} \le Z_{i,k,(q)}) \ge \frac{q}{n+1}. 
$$ 
\Halmos

\subsubsection{Aggregate bounds}
{
Fix a future month $m \in M_{\mathrm{future}}$ and let $\mathcal F$ be the $\sigma$-algebra generated by
$\{N_{i,k,\tilde m}, N_{i,k,\tilde m-12}\}_{\tilde m \in M_{\mathrm{past}}}$.
Define
\begin{align*}
  &\mathcal E_k = \{\, |N_{i,k,m} - N_{i,k,m-12}| \le \rho_{i,k} \ \ \forall i \in \I_k \,\}, \\
  &\mathcal E = \bigcap_{k \in \K} \mathcal E_k .
\end{align*}

\begin{assumption}\label{assum:indep_deviations}
  Conditional on $\mathcal F$, the deviations $\{N_{i,k,m} - N_{i,k,m-12}\}_{k \in \K,\, i \in \I_k}$ are mutually
  independent and each is symmetric about $0$.
\end{assumption}

\begin{theorem}\label{thm:agg_bound}
  Suppose Assumption~\ref{assum:indep_deviations} holds and $\rho_{i,k} > 0$, $\gamma_k$ and $\Gamma$
  are $\mathcal F$-measurable. Then, almost surely,
    \begin{align}
    & \mathbb{P}\Bigl( \Bigl| \sum_{i \in \I_k} (N_{i,k,m} - N_{i,k,m-12}) \Bigr| > \gamma_k,\ \mathcal E_k \,\Big|\, \mathcal F \Bigr) \nonumber\\
    & \qquad \le 2\exp\left( -\frac{\gamma_k^2}{2\sum_{i \in \I_k}\rho_{i,k}^2} \right), \forall k \in \K, \\
    & \mathbb{P}\Bigl( \Bigl| \sum_{k \in \K}\sum_{i \in \I_k} (N_{i,k,m} - N_{i,k,m-12}) \Bigr| > \Gamma,\ \mathcal E \,\Big|\, \mathcal F \Bigr) \nonumber\\
    & \qquad \le 2\exp\left( -\frac{\Gamma^2}{2\sum_{k \in \K}\sum_{i \in \I_k}\rho_{i,k}^2} \right).
    \label{eq:total_sum_bound}
    \end{align}
\end{theorem}
\proof{Proof.}
Define
$$
z_{i,k,m} = \frac{(N_{i,k,m} - N_{i,k,m-12})\, \mathbf{1}\{|N_{i,k,m} - N_{i,k,m-12}| \le \rho_{i,k}\}}{\rho_{i,k}} \in [-1,1].
$$
By Assumption~\ref{assum:indep_deviations}, conditional on $\mathcal F$, the $\{z_{i,k,m}\}$ are
independent. 
The truncation condition $|N_{i,k,m} - N_{i,k,m-12}| \le \rho_{i,k}$ is unchanged when $N_{i,k,m} - N_{i,k,m-12}$ is replaced by $N_{i,k,m-12} - N_{i,k,m}$, so $z_{i,k,m}$ and $-z_{i,k,m}$ also have the same conditional distribution. Therefore, $z_{i,k,m}$ is symmetric about zero and centered.
Being bounded in $[-1,1]$, it is sub-Gaussian with variance proxy $1$, satisfying Assumptions~3.2 and~3.3 in \cite{bertsimas2021probabilistic}.

To apply Theorem~3.4 from \cite{bertsimas2021probabilistic}, let
$\mathbf{P} = \mathrm{Diag}(\rho_{i,k})_{i \in \I_k}$ and $\mathbf{x}^+ = \mathbf{1}_{\I_k}$.
On the event $\mathcal E_k$, every indicator equals one, so $N_{i,k,m} - N_{i,k,m-12} = \rho_{i,k} z_{i,k,m}$
for all $i \in \I_k$, and therefore
$$
\Big\{ \sum_{i \in \I_k} (N_{i,k,m} - N_{i,k,m-12}) > \gamma_k \Big\} \cap \mathcal E_k
\ \subseteq\ \Big\{ \mathbf{z}_{k,m}^\top \mathbf{P}^\top \mathbf{x}^+ > \gamma_k \Big\}.
$$
Applying the theorem gives
\begin{align}
& \mathbb{P}\Bigl( \sum_{i \in \I_k} (N_{i,k,m} - N_{i,k,m-12}) > \gamma_k,\ \mathcal E_k \,\Big|\, \mathcal F \Bigr) \nonumber\\
& \le \mathbb{P}\bigl( \mathbf{z}_{k,m}^\top \mathbf{P}^\top \mathbf{x}^+ > \gamma_k \,\big|\, \mathcal F \bigr) \nonumber\\
& \le \exp\left( -\frac{\gamma_k^2}{2 \|\mathbf{P}^\top \mathbf{x}^+\|^2_2} \right) \nonumber\\
& = \exp\left( -\frac{\gamma_k^2}{2\sum_{i \in \I_k}\rho_{i,k}^2} \right).
\end{align}
Conversely, with $\mathbf{x}^- = -\mathbf{1}_{\I_k}$,
$$
\Big\{ \sum_{i \in \I_k} (N_{i,k,m-12} -  N_{i,k,m}) > \gamma_k \Big\} \cap \mathcal E_k
\ \subseteq\ \Big\{ \mathbf{z}_{k,m}^\top \mathbf{P}^\top \mathbf{x}^- > \gamma_k \Big\},
$$
so that
$\mathbb{P}\big( \sum_{i \in \I_k} (N_{i,k,m-12} + N_{i,k,m}) > \gamma_k,\ \mathcal E_k \,\big|\, \mathcal F \big)
\le \exp\big(-\gamma_k^2 / (2\sum_{i \in \I_k}\rho_{i,k}^2)\big)$.
Applying the union bound yields the two-sided bound
\begin{align*}
    &\mathbb{P}\left( \left| \sum_{i \in \I_k} (N_{i,k,m} - N_{i,k,m-12}) \right| > \gamma_k,\ \mathcal E_k
    \,\Big|\, \mathcal F \right) \\
    &\le 2\exp\left( -\frac{\gamma_k^2}{2\sum_{i \in \I_k}\rho_{i,k}^2} \right).
\end{align*}
\eqref{eq:total_sum_bound} follows from the same argument, replacing $\gamma_k$ by $\Gamma$,
$\mathcal E_k$ by $\mathcal E$, and the per-surgeon sum by the total sum over $k \in \K$ and
$i \in \I_k$.
\Halmos
}

\begin{corollary}\label{cor:coverage}
Suppose $\{Z_{i,k,\tilde m}\}_{\tilde m \in M_{\mathrm{past}}} \cup \{Z_{i,k,m}\}$ are exchangeable and~\ref{assum:indep_deviations} holds. Let
$\rho_{i,k} = Z_{i,k,(q_{i,k})}$ with $q_{i,k} \in \{1,\dots,n\}$. Then, for a future month
$m \in M_{\mathrm{future}}$,
\begin{align}
& \mathbb{P}\bigl( \mathbf{N}_m \notin \mathcal{U}_{\mathbf{N}_m} \bigr)  \le \sum_{k\in\K} \sum_{i\in\I_k} \frac{n+1-q_{i,k}}{n+1} \nonumber\\
& \quad + \mathbb{E}\biggl[ \sum_{k\in\K} 2\exp\left( -\frac{\gamma_k^2}{2\sum_{i\in\I_k}\rho_{i,k}^2} \right) \nonumber\\
& \qquad + 2\exp\left( -\frac{\Gamma^2}{2\sum_{k\in\K}\sum_{i\in\I_k}\rho_{i,k}^2} \right) \biggr],
\label{eq:coverage}
\end{align}
where the expectation is over the historical data generating $\mathcal F$.
\end{corollary}

\proof{Proof.}
Define the aggregate failure events
\begin{align*}
&\mathcal{A}_k = \Big\{ \Big|\sum_{i\in\I_k} (N_{i,k,m} - N_{i,k,m-12})\Big| > \gamma_k \Big\}, \\
&\mathcal{A} = \Big\{ \Big|\sum_{k\in\K}\sum_{i\in\I_k} (N_{i,k,m} - N_{i,k,m-12})\Big| > \Gamma \Big\}.
\end{align*}
Since $Z_{i,k,m} = |N_{i,k,m} - N_{i,k,m-12}|$, the element-wise constraints of $\mathcal U_{\mathbf N_m}$ all hold exactly on $\mathcal E$, so
$\{\mathbf{N}_m \notin \mathcal{U}_{\mathbf{N}_m}\} = \mathcal E^c \cup \bigcup_{k} \mathcal A_k \cup \mathcal A$.
Writing each $\mathcal A_k \subseteq (\mathcal A_k \cap \mathcal E) \cup \mathcal E^c$, and likewise for $\mathcal A$, and using $\mathcal E \subseteq \mathcal E_k$,
\begin{align*}
\mathbb{P}\big(\mathbf{N}_m \notin \mathcal{U}_{\mathbf{N}_m}\big)
\le & \mathbb{P}(\mathcal E^c) + \sum_{k\in\K} \mathbb{P}(\mathcal A_k \cap \mathcal E_k) \\
& + \mathbb{P}(\mathcal A \cap \mathcal E).
\end{align*}
By Theorem~\ref{thm:element_coverage} and a union bound over pairs $(i,k)$,
$\mathbb{P}(\mathcal E^c) \le \sum_{k}\sum_{i\in\I_k} \frac{n+1-q_{i,k}}{n+1}$.

Recall that $\rho_{i,k}$, $\gamma_k$ and $\Gamma$ are $\mathcal F$-measurable.
Any type with $\rho_{i,k} = 0$ has $N_{i,k,m} - N_{i,k,m-12} = 0$ on $\mathcal E$ and  does not contribute to the sums in $\mathcal A_k$ or $\mathcal A$. We drop such types and apply
Theorem~\ref{thm:agg_bound} to the rest. Theorem~\ref{thm:agg_bound} then gives,
almost surely,
\begin{align*}
&\mathbb{P}(\mathcal A_k \cap \mathcal E_k \mid \mathcal F)
  \le 2\exp\!\left(-\frac{\gamma_k^2}{2\sum_{i\in\I_k}\rho_{i,k}^2}\right), \\
&\mathbb{P}(\mathcal A \cap \mathcal E \mid \mathcal F)
  \le 2\exp\!\left(-\frac{\Gamma^2}{2\sum_{k}\sum_{i\in\I_k}\rho_{i,k}^2}\right).
\end{align*}
Taking expectations, using $\mathbb{P}(\cdot) = \mathbb{E}[\mathbb{P}(\cdot \mid \mathcal F)]$, and
combining the three bounds gives~\eqref{eq:coverage}.
\Halmos

\subsection{Modeling of Logistical Constraints} \label{app:feasibility_constraints}
The following set of logistical constraints ensure the feasibility of the blocks.
\begin{align}
& \sum_{g \in \G} z_{t,h,r}^g \le 1, \nonumber\\
& \qquad \forall r \in \R,\ t \in \T_w,\ h \in \mathcal{H}, \label{s2:const_unique_block}\\
& \sum_{r \in \R} \sum_{i \in \I_k} x_{t,h,r}^{i,k} \le 1, \nonumber\\
& \qquad \forall k \in \K,\ t \in \T_w,\ h \in \mathcal{H}, \label{s2:const_unique_surgery}\\
& \sum_{(i,k):\, k \in \K_g} x_{t,h,r}^{i,k} \le z_{t,h,r}^g, \nonumber\\
& \qquad \forall g \in \G,\ r \in \R,\ t \in \T_w,\ h \in \mathcal{H}, \label{s2:const_block_surgery}\\
& d_i \Bigl( \sum_{n=0}^{N} x_{t,h+n d_i,r}^{i,k} - x_{t,h-1,r}^{i,k} - N \Bigr) \nonumber\\
& \qquad \le \sum_{h'=h+N d_i}^{h+(N+1)d_i-1} x_{t,h',r}^{i,k}, \nonumber\\
& \qquad \forall k \in \K,\ i \in \I_k,\ r \in \R,\ t \in \T_w,\ h \in \mathcal{H}, \nonumber\\
& \qquad \forall N \in \Bigl\{1, \dots, \min\Bigl( \frac{43-h}{d_i},\, D^w_{i,k} - 1 \Bigr)\Bigr\}. \label{s2:const_no_split}
\end{align}
Constraint \eqref{s2:const_unique_block} ensures each room is occupied by no more than 1 group at any given time and constraint \eqref{s2:const_unique_surgery} ensures each surgeon is performing at most one surgery at any given time. Constraint \eqref{s2:const_block_surgery} obeys the definition of blocks that at most one surgeon $k$ can have at most one ongoing surgery at a given time in a room $r$ only if their block occupies the room $r$ at that time. 
Finally, since the decision variables are discrete, it is possible a surgery of duration $d_i$ is split up across multiple units within a day. To avoid this, we introduce constraint \eqref{s2:const_no_split} to make sure that if a surgery starts at time $h$, then every time point until $h+d_i$ must also be occupied by the same surgery.

\subsection{Uncertainty in Length of Stay } \label{app:pro}
To account for uncertainty in length of stay, we adopt a probabilistic robust optimization approach \cite{pro_thesis} tailored for uncertain data with right-skewed distributions such as length of stay. 
Let $L_c$ denote possible lengths of stay of surgery $c$ obtained from historical data of the same type sorted in ascending order. Let $\phi_{c,j}$ denote whether length of stay of surgery $c$ corresponds to the $j$th possible length $L_{cj}$, namely 
$$\phi_{c,j} = \begin{cases}
        1 \quad \text{if } \ell_c = L_{cj}, \\
        0 \quad \text{otherwise}.
\end{cases}$$
Then the census constraint \eqref{s3:census} can be rewritten as 
\begin{align}\label{const:census_robust}
    \Omega \ge \sum_{c \in \mathcal{C}} \sum_{j=1}^{|L_i|} \sum_{t'= t- L_{c,j}+1}^t \sum_{r \in \R} \sum_{h \in \mathcal{H}} \frac{{\phi_{c,j}}x^{c}_{t',h,r}}{d_c} \quad \forall t \in \T
\end{align}
where $\phi$ is in the uncertainty set given by 
\begin{align*}
    &\mathcal{U}_\ell = \\
    &\left\{
    \begin{array}{ll}
    \boldsymbol{\phi}: & -\frac{1}{|\mathcal{C}|} \displaystyle \sum_{c \in \mathcal{C}} \sum_{j=1}^{|L_c|}  \log\left(\frac{|L_c|+1-j}{|L_c|} \right)\phi_{c,j} \le \Gamma_\ell, \\
    &  \displaystyle \sum_{j=1}^{|L_c|} \phi_{c,j} = 1 \quad \forall c \in \mathcal{C} 
    \end{array}
    \right\}.
\end{align*}

The inner maximization problem for each day $t$ is given by 
\begin{align*}
    \max_{\boldsymbol{\phi}}  \quad &  \sum_{c \in \mathcal{C}} \sum_{j=1}^{|L_i|} \sum_{t'= t- L_{ij} +1}^t \sum_{r \in \R} \sum_{h \in \mathcal{H}} \frac{\phi_{c,j}x^{c}_{t',h,r}}{d_c} \\
    \text{s.t.} \quad & -\frac{1}{|\mathcal{C}|} \sum_{c\in \mathcal{C}} \sum_{j=1}^{|L_c|}  \log\left(\frac{|L_c|+1-j}{|L_c|} \right )\phi_{c,j} \le \Gamma_\ell, \\
    & \sum_{j=1}^{|L_c|} \phi_{c,j} = 1, \quad \forall c \in \mathcal{C}, \\
    & \phi_{cj} \ge 0 \quad \forall c, j.
\end{align*}
By linear strong duality, this problem is equivalent to 
\begin{align*}
    \min_{\alpha_t \ge 0, \boldsymbol{\beta}_t} \quad & |\mathcal{C}| \Gamma_\ell \alpha_t + \sum_{c \in \mathcal{C}} \beta_{c,t} \\
    \text{s.t.} \quad & -\log\left(\frac{|L_c|+1-j}{|L_c|} \right )\alpha_t + \beta_{c,t} \\
    &\ge \sum_{h \in \mathcal{H}} \sum_{r \in \R} \sum_{t' = t- L_{cj} + 1}^t \frac{x^{c}_{t,h,r}}{d_c} & \quad \forall t,c,j. \\
\end{align*}
Then the robust counterpart for constraint \eqref{const:census_robust} is given by the following constraints, 
\begin{align*}
& \Omega \ge |\mathcal{C}| \Gamma_\ell \alpha_t + \sum_{c \in \mathcal{C}} \beta_{c,t}, \quad \forall t \in \T, \\
& -\log\left( \frac{|L_c|+1-j}{|L_c|} \right) \alpha_t + \beta_{c,t} \\
& \qquad \ge \sum_{h \in \mathcal{H}} \sum_{r \in \R} \sum_{t' = t - L_{cj} + 1}^{t} \frac{x^{c}_{t',h,r}}{d_c}, \\
& \qquad \forall t \in \T,\ c \in \mathcal{C},\ j \in \{1, \dots, |L_c|\}, \\
& \alpha_t \ge 0, \quad \forall t \in \T.
\end{align*}

\subsection{Simulation of Demand}\label{sec:sim}
To assess how each block schedule performs beyond the single realized demand, we simulate 100 demand scenarios for every week of the test period. For each week of the month, we model the joint weekly demand for all surgery types identified (surgeon, duration) pairs.
Each surgery type's marginal mean in a week is its average demand over the corresponding weeks in the last 12 training months. 
The variance is estimated from its historical detrended fluctuations.  We draw counts from a Poisson distribution or from a negative binomial distribution when demand is more variable than Poisson allows. To capture the correlated tendency of demand across different surgery types, we generate correlated normal variables using a correlation matrix estimated from historical data and transform them into counts using its surgery type's distribution. Each scenario is evaluated against the fixed block schedules in the same way as realized demand. 

\subsection{Computation Time}
Table \ref{fig:run_time} reports the computation times for all three stages. 
\begin{table}[h!]
    \centering
    \begin{tabular}{l}
    \includegraphics[width=0.6\linewidth]{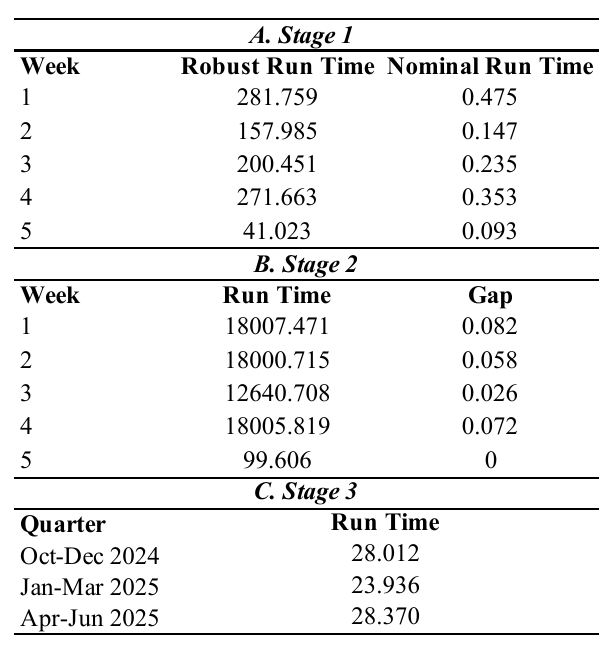}
    \end{tabular}
    \caption{Computation Time}
    \label{fig:run_time}
    {\footnotesize All computation times are reported in seconds. Panel A reports the  computation times for the Stage 1 nominal demand estimation problem and robust demand estimation problem solved with cutting-planes, averaged across different $(\omega, \beta, p)$ combinations. Panel B reports the computation times for the Stage 2 block allocation problem, averaged across the three planning horizons (Oct-Dec 2024, Jan-Mar 2025, and Apr-Jun 2025). A time limit of 18,000 seconds and tolerance gap of 0.05 were used. Panel C reports the computation time for Stage 3 surgery scheduling problem, averaged across all surgeries in the planning horizon. A time limit of 100 seconds and tolerance gap of 0.05 were used. All stages were solved using Gurobi and JuMP in Julia.   }
\end{table}

\end{document}